\documentclass[12pt]{amsart}
\usepackage{amsmath}
\usepackage{amssymb}
\usepackage{amsfonts}
\usepackage{color}

\usepackage{amsthm}
\usepackage{mathrsfs}
\usepackage{pdfpages}
\usepackage{comment}
\newtheorem {theorem}{Theorem}[section]      
\newtheorem {lemma}[theorem]{Lemma}     
\newtheorem {corollary}[theorem]{Corollary}     

\newtheorem {proposition}[theorem]{Proposition}

\theoremstyle{definition}

\newtheorem {remark}[theorem]{Remark}
\numberwithin{equation}{section}
\newcommand{\C}{\mathbb C}    \newcommand{\R}{\mathbb R}   \newcommand{\Z}{\mathbb Z} 	\newcommand{\N}{\mathbb N}

\newcommand{\V}{\mathbb V}
\newcommand{\T}{\mathbb T}
\newcommand{\A}{\mathbb A}
\newcommand{\W}{{\mathbb{V}}^{\perp_H}}
\newcommand{\gea}{\ge^{\mathrm{a}}}
\newcommand{\lea}{\le^{\mathrm{a}}}
\newcommand{\norm}[1]{{\left\|{#1}\right\|}} 

\title{Asymptotic behavior of the Bochner-Schrödinger operator on Quasi-Tori}
\author[N. Askour, Y. Omari and M. Ziyat]{Nour eddine Askour, Youssef Omari and Mohammed Ziyat}
\address{N. Askour: Department of Mathematics, Sultan My Slimane University, Faculty
	of Sciences and Technics (M'Ghila), Beni Mellal, Morocco.}
\email{askour2a@gmail.com}
\address{Y. Omari: LAGA, Department of Mathematics,  Faculty of Sciences, Ibn Tofail University, Kenitra, Morocco.}
\email{omariysf@gmail.com \& 
youssef.omari@uit.ac.ma}
\address{ M. Ziyat: LAMA, Mohammed V University in Rabat, Faculty of Sciences, Rabat, Morocco.}
\email{ziyatmohammed17@gmail.com \& 
mohammed.ziyat@fsr.um5.ac.ma}


\begin{document}
\begin{abstract}
		We consider the Bochner-Schrödinger operator, defined as the Bochner Laplacian on a positive theta line bundle over a quasi-torus, perturbed by a compactly supported electric potential. We establish the asymptotic behavior of the discrete spectrum near the essential spectrum.
\end{abstract}

\maketitle


\section{Introduction \label{S-1}}


A \emph{quasi-torus} is a complex abelian Lie group of the form \( X = \mathbb{C}^g / \Gamma \), where \( \Gamma \) is a discrete subgroup of \( (\mathbb{C}^g, +) \). When \( \Gamma \) is a full-rank lattice (i.e., \(\mathrm{rank}\, \Gamma = 2g\)), \( X \) is a compact complex torus. The study of functions on quasi-tori originates with the work of Cousin, who investigated triply periodic functions in two complex variables and showed the existence of two-dimensional quasi-tori without any non-constant holomorphic functions—these are now known as Cousin groups.
This line of inquiry was further developed by Kopfermann, who extended the theory of meromorphic functions on complex tori to higher dimensions. Later, Capocasa and Catanese (see \cite{Capocasa-Catanese1991}) established that the existence of a non-degenerate meromorphic function on a quasi-torus is equivalent to the validity of the Generalized Riemann Relations. Takayama \cite{Takayama} contributed to this theory by proving Lefschetz-type theorems on quasi-tori, and more recently, Chan \cite{Chan} has studied index theorems in the same context.

In the context of spectral theory on quasi-tori, the Bochner Laplacian associated with a positive theta line bundle was considered for the first time by the third author and Intissar \cite{Intissar-Ziyat-2020}. More specifically, this operator admits a canonical realization as a magnetic Laplacian acting on complex-valued functions that satisfy a certain functional equation. Its spectrum consists of discrete eigenvalues of the form \( \pi m \), where \( m = 0, 1, \cdots \). A concrete description of the eigensections corresponding to each eigenvalue was obtained in terms of Hermite and complex Hermite polynomials. The associated Bargmann transform for each Landau level is discussed in \cite{Ziyat}.

In the special case where \( X \) is a compact complex torus, the spectral analysis was carried out in \cite{Hano-1981} using Selberg-type techniques. In that setting, the elements of an orthonormal basis of each eigenspace are explicitly constructed by applying certain linear differential operators---referred to in the literature as raising operators to holomorphic theta functions. Also, the reproducing kernel associated with each eigenspace was computed in \cite{Ghanmi-Intisar-2008} using a periodization principle.

In particular, the Euclidean space \( \mathbb{C}^g = \mathbb{R}^{2g} \) can be viewed as a quasi-torus corresponding to the trivial subgroup \( \Gamma = \{0\} \). In this context, the magnetic Laplacian is known in the literature as the Landau Hamiltonian with a constant magnetic field. Its spectral properties are well understood. The associated Schrödinger operator—i.e., the Landau Hamiltonian perturbed by an electric potential $V$, has also been widely studied. Specifically, the asymptotic behavior of the discrete spectrum of the Schrödinger operator has been thoroughly investigated in the case where the potential \( V \) decays either polynomially or exponentially at infinity \cite{Raikov1}. When \(V\) has compact support, the foundational work in higher dimensions is due to Melgaard and Rozenblum \cite{Melgard-Rozenblum-2003}, who derived a universal formula (independent of \(V\)) describing the convergence of eigenvalues to the Landau levels. A one-dimensional analog of this result was independently obtained in \cite{Raikov-Warzel-2002}. Later, Filonov and Pushnitski \cite{Filonov-Pushnitski-2006} refined this analysis using orthogonal polynomials associated with \(\operatorname{supp} V\). A metric perturbation of the Landau Hamiltonian was also considered in \cite{Rozenblum-Tashchiyan2,Lungenstrass-raikov}, where the asymptotic behavior of the discrete spectrum near the Landau levels was analyzed.

Finally, we note that the discrete subgroups of $(\mathbb{C}, +)$ fall into one of the following three categories:
\(
\Gamma = \{0\}, \quad \Gamma = \alpha \mathbb{Z}\)  for some  \( \alpha \in \mathbb{C} \setminus \{0\}\), or \( \Gamma = \mathbb{Z} + \tau \mathbb{Z} \text{ with } \Im(\tau) > 0.
\)
The only remaining case, in one dimension, is the one that corresponds to the cylindrical surface, which was studied in \cite{Benahmadi-Ziyat}. The asymptotics were obtained using techniques similar to those developed in \cite{Melgard-Rozenblum-2003, Raikov-Warzel-2002}.
 In higher dimensions, the problem becomes significantly more intricate due to the geometry of the quasi-torus and the structure of eigensections, as we will explore later in this paper.

To state our main result, let \( \Gamma \) be a discrete subgroup of \( (\mathbb{C}^g,+) \) that we assume spans \( \mathbb{C}^g \) over $\C$. Consequently, \( \Gamma \) has rank \( g + r \), with \( r \ge 0 \).
Let \( H \) be a positive definite Hermitian form on \( \mathbb{C}^g \times \mathbb{C}^g \), whose imaginary part \( \Im H = E \) takes integral values on \( \Gamma \times \Gamma \). A classical lemma due to Frobenius (see \cite{Abe-Kopfermann2001}) implies that there exists a positive integer \( s \), such that
\begin{equation}\label{rank-E}
\operatorname{rank}(E = \Im H) = 2r + 2s, \quad \text{with } 0 \le 2s \le g - r.
\end{equation}
Moreover, there exists a \( \mathbb{Z} \)-basis \( \omega_1, \dots, \omega_{g+r} \) of \( \Gamma \), and positive integers \( e_1, \dots, e_{r+s} \), such that
\begin{equation} \label{matrixkind}
\left( E(\omega_i, \omega_j) \right)_{ij} = 
\begin{pmatrix}
0 & 0 & D \\
0 & 0 & 0 \\
-D & 0 & 0
\end{pmatrix},
\end{equation}
where \( D \) is a diagonal matrix of size \( r + s \), whose diagonal entries are the \( e_i \).

This structure shows that \( \Gamma \) can be written as
\[
\Gamma \sim \mathbb{Z}^{g-s} + \tau \mathbb{Z}^{r+s},
\]
for some \( \tau \in \mathbb{C}^{g \times (r+s)} \). Furthermore, the matrix \( B := \left(H(\omega_i, \omega_j)\right)_{1 \le i,j \le g-s} \) is real, symmetric, and positive definite.

The Bochner Laplacian \( \nabla^* \nabla \) acting on the space of \( L^2 \)-sections of a positive theta line bundle (defined in Section~\ref{S-2}) can be realized as the magnetic Laplacian
\[
\Delta_X = -\sum_{j,\ell=1}^{g} h^{j\ell} \frac{\partial^2}{\partial z_\ell \partial \bar{z}_j} + \pi \sum_{j=1}^{g} \bar{z}_j \frac{\partial}{\partial \bar{z}_j},
\]
on the space \( L^2_H(X) \) of Borel measurable functions satisfying the functional equation
\begin{equation} \label{funct-equa1}
f(z + \gamma) = \chi(\gamma) \, e^{\pi H(z + \gamma/2, \gamma)} f(z),
\end{equation}
for almost every \( z \in \mathbb{C}^g \) and every \( \gamma \in \Gamma \), and such that the norm
\[
\|f\|_X^2 := \int_{F_\Gamma} |f(z)|^2 e^{-\pi H(z,z)} \, dA(z) < \infty
\]
is finite. Here, \( F_\Gamma \) is a fundamental domain for \( \Gamma \) in \( \mathbb{C}^g \), and \( dA \) denotes the Lebesgue measure.

The spectrum of \( \Delta_X \) consists of the so-called Landau levels (see \cite{Intissar-Ziyat-2020}):
\[
\sigma(\Delta_X) = \{ 0, \pi, 2\pi, \cdots \}.
\]
Moreover, when \( \Gamma \) is not a full-rank lattice, the spectrum of the Bochner Laplacian coincides with its essential spectrum, that is,
\[
\sigma(\Delta_X) = \sigma_{\mathrm{ess}}(\Delta_X)=\{ 0, \pi, 2\pi, \cdots \}.
\]
In contrast, when \( \Gamma \) is a lattice of rank \( 2g \), the associated complex torus \( X = \mathbb{C}^g / \Gamma \) is compact, and the spectrum of \( \Delta_X \) is  discrete, i. e. $\sigma(\Delta_X) = \sigma_{\mathrm{dis}}(\Delta_X)=\{ 0, \pi, 2\pi, \cdots \}$.

Since the spectral structure differs significantly in the compact case, we will assume throughout the remainder of this paper that \( \Gamma \) is a discrete subgroup of \( \mathbb{C}^g \) of rank strictly less than \( 2g \).

Let \( V \) be a compactly supported non-negative function on \( \mathbb{C}^g / \Gamma \). Then the operator \( V^{1/2} (\Delta_X + 1)^{-1/2} \) is compact (see Proposition~\ref{prop:vr-compact} below), and hence \( \Delta_X \) and \( \Delta_X \pm V \) share the same essential spectrum. The perturbed operator \( \Delta_X \pm V \) may have discrete eigenvalues that accumulate only at Landau levels. Since \( V \ge 0 \), the eigenvalues of \( \Delta_X + V \) (resp. \( \Delta_X - V \)) can accumulate to a Landau level \( \pi q \) only from above (resp. from below) see \cite{Birman-Solomjak}.

To describe the main results, we recall the counting function: for an open interval \( I \subset \mathbb{R} \), let \( \mathbb{P}_I(T) \) denote the spectral projection of a self-adjoint operator \( T \) onto \( I \). Then
\[
N_I(T) := \operatorname{rank} \mathbb{P}_I(T)
\]
is the number of eigenvalues of \( T \) in \( I \), counted with multiplicities. In particular, we define
\[
N_\ell^-(\lambda) := N_{(\pi(\ell-1), \pi \ell - \lambda)}(\Delta_X - V), \quad
N_\ell^+(\lambda) := N_{(\pi \ell + \lambda, \pi(\ell+1))}(\Delta_X + V).
\]

The following theorem constitutes the main result of this paper.
\begin{theorem} 
Suppose that $\Gamma$ spans $\mathbb{C}^g$ over $\mathbb{C}$, and let $V$ be a nonnegative compactly supported function on $X=\mathbb{C}^g/\Gamma$. Suppose also that $V \geq \delta > 0$ on some open subset of $X$. Then, for every $\ell \in \mathbb{Z}^+$, we have
\[
N_\ell^\pm(\lambda) \asymp \bigl|\log(\lambda)\bigr|^{\frac{g-r}{2}}.
\]
\end{theorem}
	To prove this theorem, we adopt the same method as in \cite{Melgard-Rozenblum-2003,Raikov-Warzel-2002,Filonov-Pushnitski-2006}, which consists of reducing the problem to the analysis of the asymptotic behavior of certain Toeplitz operators acting on the eigenspaces. This is followed by the application of variational techniques to describe the asymptotic behavior of each Toeplitz operator. However, the resulting Toeplitz operators involve ``wild'' symbols—obtained by the periodization of indicator functions with Gaussian coefficients—which makes the analysis highly technical.

When $\Gamma$ does not span $\mathbb{C}^g$ over $\mathbb{C}$, the space $\mathbb{C}^g$ can be decomposed as
\[
\mathbb{C}^g = \mathcal{V} \oplus \mathcal{V}^\perp,
\]
where $\mathcal{V} = \operatorname{span}_{\mathbb{C}}(\Gamma)$ and $\mathcal{V}^\perp$ its orthogonal with respect to $H$. 
Then, combining the above result with \cite{Melgard-Rozenblum-2003}, we obtain the following asymptotics:
\[
N_\ell^\pm(\lambda)
\asymp 
\frac{\bigl|\log(\lambda)\bigr|^{\dim \mathcal{V}^\perp + \tfrac{\dim \mathcal{V}-r}{2}}}
{\bigl(\log|\log(\lambda)|\bigr)^{\dim \mathcal{V}^\perp}}.
\]

We finally note that when $\Gamma$ is a simple discrete subgroup of $\mathbb{C}^g$, the above result can be improved. More precisely, let $\Gamma$ be an \emph{isotropic} subgroup of $\mathbb{C}^g$, meaning that the imaginary part of the Hermitian form, $E = \Im(H)$, vanishes on $\Gamma \times \Gamma$. Then it is necessary that $k := \operatorname{rank}(\Gamma)\le g$.
We have:
\begin{theorem}\label{isotropic-case}
Let $\Gamma$ be an isotropic subgroup of $\mathbb{C}^g$ of rank $k\le g$, and let $V$ be a nonnegative compactly supported function on $\C^g/\Gamma$ such that $V \geq \delta > 0$ on some open subset of $\C^g/\Gamma$. Then, for every $\ell \in \Z^+$, we have
\begin{align*}
N_\ell^\pm(\lambda) \sim \binom{\ell + g - 1}{g - 1}\frac{\det(B)^{\frac{1}{2}}\operatorname{Vol}(S^{k}) \mathcal B\left(g-k+1,\frac{k}{2}\right)}{(2\pi)^{k/2}2^{k+1}(g-k)!}\frac{|\log \lambda|^{g-\frac{k}{2}}}{\left(\log|\log\lambda|\right)^{g-k}}.
\end{align*}
Here $\operatorname{Vol}(S^{k})$ denotes the volume of the unit sphere in $\mathbb{R}^{k}$, and $\mathcal B(\cdot,\cdot)$ denotes the classical beta function.
\end{theorem}

The paper is organized as follows. In Section~\ref{S-2}, we recall the spectral properties of the Bochner Laplacian on positive theta line bundle over a quasi-torus. We establish the meromorphic continuation of its resolvent and prove the stability of the essential spectrum. In Section~\ref{S-3}, we state and prove our main result in the case where $\Gamma$ spans $\C^g$ over $\C$ and \( g - r - 2s = 0 \). In Section~\ref{S-4}, we show that, under an appropriate change of variables, the case $g-r-2s>0$ can be reduced to the situation studied in Section~\ref{S-3}. Section~\ref{S-5} is devoted to the particular situation where $\Gamma$ is isotropic, and we prove Theorem~\ref{isotropic-case}. In Section~\ref{S-6}, we discuss the general case of $\Gamma$. The article ends with an Appendix, where we recall some results on Toeplitz matrices.

{\bf Notations:} Throughout this paper, we will use the following notations:
\begin{itemize}
    \item  For a symmetric bilinear form $B$ with Gram matrix $B$, $zBw=B(z,w)$,
   \item For $x=(x_1,\cdots,x_p)$ and $y=(y_1,\cdots,y_p)$, $\displaystyle xy=\sum_{i=1}^px_iy_i.$
    \item \( \lesssim \) means less than or equal to up to a constant depending only on the Landau level.
    \item We write $A\asymp B$ if the inequalities $A\lesssim B$ and $B\lesssim A$ hold simultaneously.
    \item The indicator function of a set $A$ is denoted by $\mathbf{1}_A$.
\end{itemize}


\section{On the magnetic Laplacian \label{S-2}}



\subsection{Spectral properties of $\Delta_{\C^g}$ on $L^2(\C^g,e^{-\pi H(z,z)}dA(z))$} 

	
In this subsection, we recall some well-known spectral properties of the operator \( \Delta_{\mathbb{C}^g} \) acting on the space \( L^2(\mathbb{C}^g, e^{-\pi H(z,z)} \, dA(z)) \), which corresponds to the case \( \Gamma = \{0\} \). By performing the change of variables \( w = H^{1/2} z \), one sees that \( \Delta_{\mathbb{C}^g} \) reduces to the classical magnetic Laplacian.
\begin{equation}\label{magneticlaplacian}
	\Box=-\sum_{j=1}^g
	\frac{\partial^2}{\partial w_j \partial \bar w_j} +\pi\bar w_j
	\frac{\partial}{\partial \bar w_j}
\end{equation}
on the Hilbert space $L^2(\C^g,e^{-\pi|w|^2}dA(w))$. The spectral properties of this operator are well known in the literature \cite{Askour-Intissar-Mouayn}. Using this equivalence, we can summarize the main spectral features of \( \Delta_{\mathbb{C}^g} \) on \( L^2(\mathbb{C}^g, e^{-\pi H(z,z)} \, dA(z)) \) as follows:
\begin{proposition} \label{Propositionfree}\quad
\begin{itemize}
    \item[IP:] The operator \( \Delta_{\mathbb{C}^g} \) is invariant under the action of the Weyl representation \( T_a \), for every \( a \in \mathbb{C}^g \), where \( T_a \) is defined by
\begin{equation}
    [T_{a}f](z) := e^{-\pi H(z,a) - \frac{\pi}{2} H(a,a)} f(z+a), \quad z \in \mathbb{C}^g.
    \label{weylop}
\end{equation}
    \item[S:] 
      The spectrum of \( \Delta_{\mathbb{C}^g} \) reduces to eigenvalues, known as the Landau levels, and is given by
\[
\sigma(\Delta_{\mathbb{C}^g}) = \{ \pi \ell \ |\ \ell \in \mathbb{Z}^+ \}.
\]
Moreover, the \( g \)-dimensional complex Hermite polynomials
\[
\mathbf{H}_{p,q}(H^{1/2}z, \overline{H^{1/2}z}), \quad p, q \in (\mathbb{Z}^+)^g,
\]
with \( |q| = \ell \), form an orthogonal basis of eigenfunctions for the eigenspace \( \mathcal{E}_{\Delta_{\mathbb{C}^g}}(\pi \ell) \).
    \item[RK:] The kernel of the orthogonal projection onto the $L^2$-eigenspace \( \mathcal{E}_{\Delta_{\mathbb{C}^g}}(\pi \ell) \) is given explicitly in terms of Laguerre polynomials by the following closed formula:
\begin{equation*}
   K_\ell(z, w) = e^{\pi H(z, w)} L_\ell^{(g-1)} \left( \pi \lvert z - w \rvert_H^2 \right),
\end{equation*}
where \( \lvert z - w \rvert_H^2 := H(z-w, z-w) \).
\end{itemize}
\end{proposition}

To give the explicit form of the resolvent kernel, we begin by recalling the confluent hypergeometric functions $F(a,b,\xi)$ and $U(a,b,\xi)$ which are two linearly independent solutions of the equation 
$$\xi y{''}+(b-\xi)y'-ay=0.$$
The function $F(a,b,\xi)$ is defined by the following series 
$$F(a,b,\xi)=\sum_{k\in\Z^+}\frac{(a)_k\xi^k}{(b)_kk!},$$
where $(a)_k$ is defined by: $(a)_0=1$ and $(a)_k=a(a+1)\times\cdots\times (a+k-1)=\frac{\Gamma(a+k)}{\Gamma(a)}$. The above series defines an analytic function in $(a,b,\xi)\in\C\times \C\setminus\{\Z^-\}\times \C$. The function $U(a,b,\xi)$ can be defined via the formula 
\begin{equation}\label{confluent-hypergeometric}
U(a, b, \xi) = \frac{\pi}{\sin \pi b} \left[ \frac{F(a, b, \xi)}{\Gamma(a - b + 1)\Gamma(b)} - \frac{1}{\Gamma(a)\Gamma(2-b)} \xi^{1 - b} F(a - b + 1, 2 - b, \xi) \right].
\end{equation}
We are only interested in the case where \( \xi \in \mathbb{R}^+ \), which defines the function \( \xi^{1 - b} \). The function \( \Gamma(a)U(a,b,\xi) \) is meromorphic in the variable \( a \), with poles at \( a = 0, -1, -2, \ldots \). 

The point \( b = n \) on the right-hand side of \eqref{confluent-hypergeometric} is a removable singularity. Moreover, the function \( \Gamma(a)U(a,b,\xi) \) admits the following integral representation:
\begin{equation}\label{repr-int-u}
    \Gamma(a)U(a,b,\xi)=\int_0^{+\infty} e^{-\xi t} t^{a-1}(1+t)^{b-a-1} \, dt, \quad \Re(\xi)>0,\ \Re(a)>0.
\end{equation}
We now have the following explicit formula for the resolvent kernel :
\begin{proposition}[\cite{Askour-Mouayn}]
    Let $R_{\C^g}(\zeta):=(\Delta_{\C^g}-\zeta)^{-1}$ be the resolvent operator of the magnetic Laplacian $\Delta_{\C^g}$ on $L^2(\C^g,e^{-\pi H(z,z)}dA(z))$. Then, the integral kernel of $R_{\C^g}(\zeta)$ is given explicitly in terms of the confluent hypergeometric function as follows 
$$
R_{\C^g}(\zeta)(z,w)=\frac1{\pi^g}\Gamma(-\frac{\zeta}{\pi})e^{\pi H(z,w)}U(-\frac{\zeta}{\pi},g; \pi|z-w|_H^2),\quad \frac{\zeta}{\pi}\in\C\setminus\Z^+.
$$
\end{proposition}


\subsection{Spectral properties of the Bochner Laplacian operator on positive theta line bundle over quasi tori}


Recall that a quasi-torus is a complex abelian group \( X = \C^g / \Gamma \),  
where \( \Gamma \) is a discrete subgroup of \( \C^g \). 
Let \( H \) be a positive definite Hermitian form on \( \C^g \times \C^g \), whose imaginary part  
\( \Im H = E \) takes integral values on \( \Gamma \times \Gamma \). In addition, let \( \chi \) be a mapping from \( \Gamma \) to the unit circle in the complex plane \( \C \) satisfying:
\begin{equation}\label{RDQ}
\chi(\gamma_1+\gamma_2)=
\chi(\gamma_1)\chi(\gamma_2)e^{i\pi E(\gamma_1,\gamma_2)}. 
\end{equation}
Then the factor of automorphy, called the  
Appell--Humbert factor,
\begin{equation} \label{eq:factor-of-automorphy-normal-form}
J_\gamma(z) = \chi(\gamma) e^{\pi H(z,\gamma) + \frac{\pi}{2} H(\gamma,\gamma)}, \qquad \gamma \in \Gamma \; ,
\end{equation}%
defines a line bundle \( L(\chi) \) over \( X \), which is considered as the quotient of the trivial bundle \( \C^g \times \C \) with respect to the action of \( \Gamma \):  
\[
\gamma \cdot (z,w) := (z+\gamma, J_\gamma(z) w), \quad \gamma \in \Gamma,\; (z,w) \in \C^g \times \C.
\]
 $L(\chi)$ is called the positive theta line bundle over $X$. In this way, we identify the Hilbert space $L^2(\C^g/\Gamma, L(\chi))$ of square-integrable sections of the line bundle $L(\chi)$, with respect to the volume measure $dA$ on $X = \C^g / \Gamma$, with the Hilbert space $L^2_H(X)$ of Borel-measurable functions satisfying:
\begin{equation}\label{funct-equa1}
 f(z+\gamma) = \chi(\gamma) e^{\pi H(z+ \frac \gamma 2,\gamma)}f(z),
 \end{equation} for almost every $z\in \C^g$ and $ \gamma\in \Gamma$ such that
 \begin{equation*}
 \norm{f}^2_{X}:=\int_{F_{\Gamma}}|f(z)|^2e^{-\pi H(z,z)}dA(z)<\infty,\label{normg1}
\end{equation*}
 where $F_{\Gamma}$ is a fundamental domain of $\Gamma$ in $\C^g$, which represents the abelian group $\C^g/\Gamma$. 
 \begin{remark}
In \cite{Intissar-Ziyat-2020}, the line bundle $L(\chi)$ is referred to as a \emph{theta line bundle} over $X$. Since $H$ is assumed to be positive definite, we shall refer to it as a \emph{positive theta line bundle} over $X$.
\end{remark}
 
The Hermitian inner product $H$ along the fibers of $L(\chi)$ is induced from the invariant inner product along the fibers $\{z\} \times \C$ of $\C^g \times \C$,
defined by
\begin{equation}\label{hermitiantrivial}
\eta^t_z(u,v) = e^{-\pi H(z,z)} u \bar{v}, \quad u,v \in \C.
\end{equation}
Denote by $\nabla$ the unique connection associated with the Hermitian inner product $H$. Then, the Bochner Laplacian $\nabla^* \nabla$ on the space of $L^2$-sections of the line bundle $L(\chi)$ is realized by the magnetic Laplacian operator $\Delta_X$ on the space $L^2_H(X)$ (see \cite{Intissar-Ziyat-2020} for more details).
	
In view of \eqref{matrixkind}, $\omega_1,\dots,\omega_{g-s}$ are $\mathbb{C}$ -linearly independent. Let $\V$ be the $(g-s)$ -dimensional complex vector space spanned by $\omega_1,\dots,\omega_{g-s}$. By $\W$ we denote its orthogonal complement with respect to $H$. Denote by $\omega_{g-s+j}^\perp$ the projection of $\omega_{g-s+j}$ onto $\W$; $j=1,\dots,r+s$. Since $\Gamma$ spans $\mathbb{C}^g$ over $\mathbb{C}$, we see that the family of vectors $(\omega_{g-s+j}^\perp)_{1\le j\le r+s}$ spans $\W$. Thus, we can extract a basis of $\W$ from this family; without performing any permutations, we may also assume that $\{\omega_{g-s+1}^\perp, \dots, \omega_{g}^\perp\}$ is a basis of $\W$. By the Gram–Schmidt process, $\W$ admits an orthonormal basis $\mu_1, \dots, \mu_s$, with respect to $H$, obtained from $\{\omega_{g-s+1}^\perp, \dots, \omega_{g}^\perp\}$.
\begin{remark}
In \cite{Intissar-Ziyat-2020}, the choice of an orthonormal basis of \( \W \) is arbitrary. However, to obtain the correct asymptotic behavior, it appears necessary to choose this basis carefully, in such a way that the projection of \( \Gamma \) onto \( \W \) tends to infinity in all directions; see Section~\ref{S-3}.
\end{remark} 

	We take $\omega_1,\cdots,\omega_{g-s},\mu_1,\cdots,\mu_s$ as $\C$-basis of $\C^g$ and we identify the elements of $\C^g$ with their complex coordinates with respect to the above basis. Then, the Hermitian form $H$ can be split as
	\begin{align} \label{Hdecomp}
	H(z,w)= \sum_{j,k=1}^{g-s} z_j\overline{w_k} H(\omega_j,\omega_k)+\sum_{j=g-s+1}^g z_j\overline{w_j},
	\end{align}
	for $z=z_1\omega_1+\cdots+z_{g-s}\omega_{g-s}+z_{g-s+1}\mu_1+\cdots+z_g\mu_s\in\C^g$.
	In view of \eqref{matrixkind}, the coefficients $H(\omega_j,\omega_k)$; $1\leq j,k\leq g-s$, are all real numbers. Then the restriction of $H$ on $\V\times\V$ induces a positive definite symmetric bilinear form $B$ given by 
	\begin{equation*}
	B(z,w)=\sum_{j,k=1}^{g-s} z_jw_k H(\omega_j,\omega_k),
	\end{equation*}
	for $z=\displaystyle\sum_{j=1}^{g-s}z_j \omega_j\in \V$. We denote also by $B=(B(\omega_j,\omega_{j'}))_{1\leq j,j'\leq g-s}$ the Gram $(g-s)\times(g-s)$-matrix associated with the bilinear form $B$.
	
	Let $\Gamma'$ be the subgroup of $\Gamma$ spanned by $\omega_1,\cdots,\omega_{g-s}$ over $\Z$. Using \eqref{RDQ}, we can see that the restriction of the map $\chi$ on $\Gamma'$ is a character; then we put 
	$$\chi(n_1\omega_1+\cdots+n_{g-s}\omega_{g-s})=e^{2i\pi(n_1\alpha_1+\cdots+n_{g-s}\alpha_{g-s})}=e^{2i\pi n\alpha}
	.$$
	In the sequel, without loss of generality, we suppose $\alpha=0$. For $j=1,\cdots,r+s$, we write 
	$\displaystyle\omega_{g-s+j}=\sum_{p=1}^{g-s}\tau_{p,j}\omega_p+\sum_{q=1}^{s}\tau_{g-s+q,j}\mu_q.$
	Then, we denote by $\tau$ the following $g\times(r+s)$-matrix 
	$$\tau:=(\tau_{q,j})_{1\leq q\leq g, 1\leq j\leq r+s}.$$ Let $\tau_1:=(\tau_{q,j})_{1\leq q\leq g-s, 1\leq j\leq r+s}$ and $\tau_2:=(\tau_{q,j})_{g-s+1\leq q\leq g, 1\leq j\leq r+s}$ be the block matrices of the matrix $\tau$
	\begin{equation}\label{decomposition-tau}
	\tau=\left(
	\begin{array}{c}
	\tau_1\\
	\tau_2
	\end{array}\right).
	\end{equation}
    By our choice of $\mu_1,\cdots,\mu_s$, the form of $\tau_2$ is as follows :
    \begin{equation}\label{tau2-form}
\tau_2=\left(\begin{matrix}
    a_1& & & & & &\\
    0&a_2& & & & &\\
    \vdots& \ddots&\ddots& & & (*)\\
    0&\cdots & 0&a_s&  & &
    \end{matrix}\right), \qquad a_i\in\R\setminus\{0\}.
    \end{equation}
	It follows that the coordinates of every element $\gamma$ in $\Gamma$ are given by 
	\begin{equation}\label{decgamma}
	\gamma=(n'+\tau_1n,\tau_2n),
	\end{equation} 
	for some $n'\in\Z^{g-s}$ and $n\in\Z^{r+s}$. In view of \eqref{matrixkind}, the restriction of the map $\chi$ on $\tau\Z^{r+s}$ is uniquely determined by its value at $\tau$. Thus, we can suppose that
	\begin{equation}\label{charatau}
	\chi(\tau n)=1.
	\end{equation}
	\begin{remark}
		If $\C^g/\Gamma$ has a non non-constant holomorphic function, then it is called a toroidal group of type $r$. Indeed, the pair $(\C^g/\Gamma,E)$, with $E(z,w):=\Im  H(z,w)$, satisfies
		the Riemann condition \cite{Capocasa-Catanese1991}, 
		and then the considered toroidal group is a quasi-abelian
		variety. In this case, the integer $s$ is called the kind of $\C^g/\Gamma$ (see \cite{Abe-Kopfermann2001}).  
	\end{remark}

Recall the explicit form of the Hermite polynomials:  
\begin{equation} \label{hermiter}
	H_{j}(t)  = (-1)^{j} \, e^{t^2} \frac{\partial^{j}} {\partial t^j} \left( e^{-t^2}\right),\quad j\in\Z^+.
\end{equation}
In what follows, we denote the \((g-s)\)-dimensional Hermite polynomials by  
\[
\mathbf{H}_j = \bigotimes_{i=1}^{g-s} H_{j_i}, \quad j = (j_1, \dots, j_{g-s}) \in (\mathbb{Z}^+)^{g-s}.
\]
We also consider the complex Hermite polynomials, defined by
\begin{align*}
H_{p,q}(w) &:= H_{p,q}(w,\overline{w}) = (-1)^{p+q}e^{\pi|w|^2}\frac{\partial^{p+q}}{\partial w^p\, \partial\overline{w}^q}\left(e^{-\pi|w|^2}\right) \\
&= \pi(-1)^{\min(p,q)} (\min(p,q))! \left|\sqrt{\pi} w\right|^{|p-q|} e^{i(p-q)\arg w} L_{\min(p,q)}^{(|p-q|)}(\pi|w|^2), \quad p,q \in \mathbb{Z}^+.
\end{align*}
Here, \( L_n^{(\alpha)}(x) \) denotes the generalized Laguerre polynomial.

Using the well-known identity:
\[
p!(-x)^{q} L_{p}^{(q-p)}(x) = q!(-x)^{p} L_{q}^{(p-q)}(x),
\]
we rewrite the complex Hermite polynomials as
\begin{align}\label{complex-Hermite}
H_{p,q}(w) = \pi(-1)^{q} q! \left(\sqrt{\pi} w\right)^{p-q} L_{q}^{(p-q)}(\pi|w|^2), \quad q \in \mathbb{Z}^+, \ p \in \mathbb{Z}^+ - q.
\end{align}

We define the \(s\)-dimensional complex Hermite polynomials by
\[
\mathbf{H}_{p,q} = \bigotimes_{i=1}^s H_{p_i,q_i}, \quad 
q = (q_1, \dots, q_s) \in (\mathbb{Z}^+)^s, \quad p = (p_1, \dots, p_s) \in (\mathbb{Z}^+)^s - q.
\]

Next, we introduce the \textbf{Hermite--theta functions}:  
\begin{align}\label{eigenfun}
\Theta_{k,j,p,q}\left((z,z^\perp)\mid\tau\right) &= e^{\frac{\pi}{2}B(z,z)} \sum_{n \in \mathbb{Z}^{r+s}} e^{i\pi \Im(\tau_1) n B \tau_1 n + 2i\pi k \tau_1 n + 2i\pi (Dn + k) z - \pi \langle z^\perp + \tfrac{1}{2} \tau_2 n, \tau_2 n \rangle_{\mathbb{C}^s}} \nonumber\\
&\quad \times \mathbf{H}_j\left(\sqrt{2\pi} B^{-1/2}(Dn + k + By)\right) \, \mathbf{H}_{p,q}(z^\perp + \tau_2 n),
\end{align}
for \(k \in \mathbb{Z}^{g-s} / D \mathbb{Z}^{r+s}\), \(j \in (\mathbb{Z}^+)^{g-s}\), \(q \in (\mathbb{Z}^+)^s\), and \(p \in (\mathbb{Z}^+)^s - q\). Note that, $Dn$ is to be understood as $(Dn,0)\in(\Z^+)^{r+s}\times(\Z^+)^{g-r-2s}$. It is not difficult to see that the series defining the function \(\Theta_{k,j,p,q}(\cdot \mid \tau)\) converges uniformly on every compact subset of \(\mathbb{C}^g\).

For notational convenience, we shall adopt the following convention in the sequel:
\[
\Psi_{j}^B(n,k;y):=\mathbf{H}_j\left(\sqrt{2\pi} B^{-1/2}(Dn + k + By)\right).
\]
In the following theorem, we summarize the basic properties of \(\Delta_X\) on \(L^2_H(X)\):
\begin{theorem} \cite{Intissar-Ziyat-2020}\label{Theor1:revision}
\begin{enumerate}
	\item[S:] The spectrum of ~$\Delta_X$ acting on $ L^2_H(X)$ reduces to eigenvalues given by the so-called Landau levels
	$\pi\ell$; $\ell\in\Z^+ $.
	\item[EF:]
	The family of functions $\Theta_{k,j,p,q}(.\big|\tau)$, for varying  $k$ in $\Z^{g-s}/D\Z^{r+s}$, $j\in(\Z^+)^{g-s}$, $q\in(\Z^+)^s$ such that $|j|+|q|=\ell$ and $p\in(\Z^+)^s-q$, constitutes an orthogonal basis of the eigenspace $\mathcal{E}_{\Delta_X}(\pi\ell)$, with norm given by 
	\begin{equation}\norm{\Theta_{k,j,p,q}(.\big|\tau)}_{X}^2=\sqrt{\pi}^{g-s}e^{2\pi k B^{-1}k}(p+q)!q!2^{|j|}j!.
	\end{equation}
    \item[RK:] The kernel of the orthogonal projection $\displaystyle{P_\ell^\Gamma: L^2_H(X)\to \mathcal{E}_{\Delta_X}(\pi\ell)}$ is given by
\begin{align*}
K_\ell^{\Gamma}(z,w)=\sum\limits_{\gamma\in \Gamma}\overline{\chi(\gamma)}K_\ell(z+\gamma,w)e^{-\pi H(z+\frac\gamma2,\gamma) }.
\end{align*}
	\end{enumerate}
\end{theorem} 

We now derive the explicit expression for the resolvent kernel. From formula \eqref{repr-int-u}, for $\Re(\zeta)<0$, we have the asymptotic behavior $U(-\frac{\zeta}{\pi},g,\sigma) \sim \sigma^{\frac{\zeta}{\pi}}$ as $\sigma\to+\infty$. Consequently, the sum
\begin{equation}
R_X(\zeta)(z,w) = \frac{1}{\pi^g}\Gamma\left(-\frac{\zeta}{\pi}\right)\sum_{\gamma\in \Gamma} \overline{\chi(\gamma)}e^{-\pi H(z+\frac{\gamma}{2},\gamma) + \pi H(z+\gamma,w)} U\left(-\frac{\zeta}{\pi},g;\pi|z+\gamma-w|_H^2\right)
\end{equation}
converges to an analytic function of $\zeta$ for $\Re(\zeta)<0$, when $z\neq w$ in any compact subset of $F_\Gamma$. 

Since $R_{\mathbb{C}^g}(\zeta)$ is bounded on $L^2(\mathbb{C}^g,e^{-\pi H(z,z)}dA(z))$ for $\Re(\zeta)<0$, the kernel $R_X(\zeta)(z,w)$ defines a bounded operator on $L^2_H(X)$ and satisfies the equation
\begin{equation*}  
(\Delta_X -\zeta)R_X(\zeta)(z,w) = \delta(z-w)
\end{equation*}
in the distributional sense.

Applying Taylor's formula, we obtain the expansion
\begin{equation}
(1+t)^{g+\frac{\zeta}{\pi}-1} = \sum_{j=0}^{n-1}\frac{(-1)^j(1-\frac{\zeta}{\pi}-g)_j}{j!}t^j + \frac{(-1)^n(1-\frac{\zeta}{\pi}-g)_n t^n}{(n-1)!}\int_0^1(1+st)^{g+\frac{\zeta}{\pi}-1-n}(1-s)^{n-1}ds,
\end{equation}
 where $(x)_n$ denotes the Pochhammer symbol.
 If $\Re(\zeta)<0$ we have
\begin{align}
    \Gamma(-\frac{\zeta}{\pi})U(-\frac{\zeta}{\pi},g,\sigma) & = \int_0^\infty e^{-\sigma t}t^{-\frac{\zeta}{\pi}-1}(1+t)^{g+\frac{\zeta}{\pi}-1} dt \nonumber\\
    & = \sum_{j=0}^{n-1}\frac{(-1)^j(1-\frac{\zeta}{\pi}-g)_j}{j!}\int_0^\infty e^{-\sigma t}t^{j-\frac{\zeta}{\pi}-1}dt+ R_n(\zeta,\sigma)\nonumber \\
    & = \sum_{j=0}^{n-1}\frac{(-1)^j(1-\frac{\zeta}{\pi}-g)_j}{j!} \frac{\Gamma(j-\frac{\zeta}{\pi})}{\sigma^{j-\frac{\zeta}{2}}} + R_n(\zeta,\sigma) \label{taylor-u},
\end{align}
where 
$$ R_n(\zeta,\sigma)=\frac{(-1)^{n}(1-\frac{\zeta}{\pi}-g)_{n}}{(n-1)!}\int_0^1(1-s)^n\left(\int_0^{+\infty}e^{-\sigma t}t^{-\frac{\zeta}{\pi}-1+n}(1+st)^{g+\frac{\zeta}{\pi}-1-n}dt\right)ds.$$

It is straightforward to verify that the function $R_n(\zeta,\sigma)$ is analytic in $\zeta$ for $\Re\left(\frac{\zeta}{\pi}\right) < n$, and satisfies the asymptotic estimate
$$
R_n(\zeta,\sigma) = O\left(\sigma^{\Re\left(\frac{\zeta}{\pi}\right)-n}\right), \quad \sigma \to +\infty.
$$
This implies that the $\Gamma$-average of $R_n(\zeta,\sigma)$:
\begin{equation*}
    \sum_{\gamma \in \Gamma} \overline{\chi(\gamma)} e^{-\pi H\left(z+\frac{\gamma}{2},\gamma\right) + \pi H(z+\gamma,w)} R_n\left(\zeta, |z+\gamma-w|_H^2\right)
\end{equation*}
is analytic in $\zeta$ for $\Re\left(\frac{\zeta}{\pi}\right) < n$, whenever $z \neq w$ in any compact subset of $F_\Gamma$.

Furthermore, the function 
\[
\sum_{\gamma \in \Gamma} \overline{\chi(\gamma)}e^{-\pi H\left(z+\frac{\gamma}{2},\gamma\right) + \pi H(z+\gamma,w)} \frac{1}{\left(\pi|z+\gamma-w|_H^2\right)^{j-\frac{\zeta}{\pi}}}
\]
is analytic in $\zeta \in \mathbb{C}$. Thus, the only singularities come from the gamma function $\Gamma$ in the first term of \eqref{taylor-u}. We have therefore established the following result:
\begin{proposition}
    The resolvent kernel of $\Delta_X$ is given by the formula 
    \begin{equation}
R_X(\zeta)(z,w)=\frac{1}{\pi^g}\Gamma(-\frac{\zeta}{\pi})\sum\limits_{\gamma\in \Gamma} \overline{\chi(\gamma)}e^{-\pi H(z+\frac\gamma2,\gamma) +\pi H(z+\gamma,w)}U\left(-\frac{\zeta}{\pi},g;\pi|z+\gamma-w|^2_H\right)
\end{equation}
and admits a meromorphic continuation to $\zeta\in \C$ with simple poles at $\zeta=\pi m$, $m\in \Z^+$.
\end{proposition}

We now establish the stability of the essential spectrum under compactly supported perturbations. Let $V$ be a nonnegative, bounded function with compact support in $\mathbb{C}^g/\Gamma$, this means that $V$ is $\Gamma$-periodic and $\operatorname{supp}(V) \cap F_\Gamma$ is compact.
\begin{proposition}\label{prop:vr-compact}
    The operator $V^{1/2}R_X(-\pi)^{1/2}$ is compact. It follows that 
    $$\sigma_{ess}(\Delta_X\pm V)=\sigma_{ess}(\Delta_X).$$
\end{proposition}
\begin{proof}
We split the resolvent kernel as follows 
\begin{equation*}
R_X(\zeta)(z,w)=R_{\C^g}(\zeta)(z,w)+\widetilde{R}(\zeta)(z,w)
\end{equation*}
where \begin{equation*}
  \widetilde{R}(\zeta)(z,w):=  \frac{1}{\pi^g}\Gamma(-\frac{\zeta}{\pi})\sum\limits_{\gamma\in \Gamma^*} \overline{\chi(\gamma)}e^{-\frac{\pi}{2}H(z+\frac\gamma2,\gamma) +\pi H(z+\gamma,w)}U\left(-\frac{\zeta}{\pi},g;\pi|z+\gamma-w|^2_H\right),
\end{equation*}
here $\Gamma^*=\Gamma\setminus\{0\}$. In this decomposition, only $R_{\C^g}(\zeta)(z,w)$ is singular, since $z,w\in F_\Gamma$ cannot be congru modulo $\Gamma$. Furthermore, $V^{1/2}R_{\C^g}(\zeta)(z,w)V^{1/2}$ is square-integrable over $F_\Gamma\times F_\Gamma$. The function $\widetilde{R}(\zeta)(z,w)$ is not singular at $z=w$ and it is bounded on $(\mbox{supp}(V)\cap F_\Gamma)\times (\mbox{supp}(V)\cap F_\Gamma)$. Thus the operator $V^{1/2}R_X(-\pi)^{1/2}$ is Gram-Schmidt and hence $V^{1/2}R_X(-\pi)^{1/2}$ is compact.
\end{proof}
Since the essential spectrum of $\Delta_X$ and $\Delta_X\pm V$ coincide. 
The spectrum of $\Delta_X\pm V$ may have discrete eigenvalues which can only accumulate to Landau levels. But since $V\ge0$, the eigenvalues of $\Delta_X+ V$ (resp. $\Delta_X-V$) can accumulate to a given Landau level $\pi \ell$ only from above (resp. from below) \cite{Birman-Solomjak}. Using the Birman-Schwinger principle and Weyl inequalities, the asymptotic estimates of  $N_\ell^\pm(\lambda)$ reduce to the asymptotic estimates of the Toeplitz operator $P_\ell^\Gamma VP_\ell^\Gamma$ (see \cite[Proposition~4.1]{Raikov-Warzel-2002}):
	\begin{proposition} For $\epsilon>0$, we have 
\begin{equation}
n_\pm(\lambda,(1-\epsilon)P_\ell^\Gamma VP_\ell^\Gamma) +O(1)\leq N_\ell^\pm(\lambda)\leq n_\pm(\lambda,(1+\epsilon)P_\ell^\Gamma VP_\ell^\Gamma)+O(1).
\end{equation}
Here 
$
n_\pm(\lambda, T) := \operatorname{rank}\,\mathbb{P}_{(\lambda,\infty)}(\pm T)
$
for a given compact operator \(T\).
\end{proposition}
Recall that the operator $P_\ell^\Gamma VP_\ell^\Gamma$ is connected to the embedding operator
$$J:  \mathcal{E}_{\Delta_X}(\pi\ell) \longrightarrow L^2(X,e^{-\pi H(z,z)}V(z)dA(z)).$$
Precisely, $P_\ell^\Gamma VP_\ell^\Gamma=J^*J$. Thus, the singular values $\mu_n$ of $J$ are exactly the eigenvalues of $P_\ell^\Gamma VP_\ell^\Gamma$. We use the following min-max principle to give the desired estimate of $\mu_n$:


Recalling that for any nonnegative compact operator $T$ on a Hilbert space $\mathcal{H}$, the counting function $n_+(\lambda,T)$ admits two equivalent variational characterizations for each $\lambda > 0$:
    \begin{align*}
        n_+(\lambda,T) & = \max \dim\left\{\mathcal{L}\subset\mathcal{H}\ :\ \langle Tx,x\rangle > \lambda\|x\|^2,\ x\in\mathcal{L}\setminus\{0\}\right\}\\
        & = \min{\rm codim}\left\{\mathcal{L}\subset\mathcal{H}\ :\ \langle Tx,x\rangle\leq \lambda\|x\|^2,\ x\in\mathcal{L}\right\}.
    \end{align*}


\section{ The case : $g-r-2s=0$ \label{S-3}}


In this section, we assume that $\Gamma$ spans $\C^g$ over $\C$.
 By our assumption, \( V \) is a nonnegative, bounded, measurable function with compact support on \( \C^g/\Gamma \). This means that \( V \) is periodic with respect to \( \Gamma \), and \( \operatorname{supp}(V) \cap F_\Gamma \) is compact in \( \C^g \) for every fundamental domain \( F_\Gamma \) representing \( \C^g/\Gamma \). We also assume that \( V \ge c > 0 \) on a nonempty open set.

Since \( g - r - 2s = 0 \) (equivalently, \( g - s = r + s \)), the matrix \( \Im(\tau_1) \) is invertible, and we can choose \( \T \times \C^s \) as a fundamental domain, where \( \T \) is the torus corresponding to the group. 
\[
\C^{r+s}/\left(\Z^{r+s} + i \Im(\tau_1)\Z^{r+s} \right).
\]
Thus, there exist open sets \( O \subset \T \) and \( U_1, U_2 \subset \C^s \) such that
\[
c \mathbf{1}_{O \times U_1} \le V \le C \mathbf{1}_{\T \times U_2}, \qquad \text{on } F_\Gamma,
\]
where $c$ and $C$ are positive constants. We define bounding functions on the fundamental domain \( F_\Gamma \):
\[
V^- := c \mathbf{1}_{O \times U_1}, \quad V^+ := C \mathbf{1}_{\mathbb{T} \times U_2},
\]
which extends to \( \mathbb{C}^g \) by \( \Gamma \)-periodicity. These satisfy the following inequality almost everywhere: 
\[
V^- \leq V \leq V^+, \qquad \text{on } \mathbb{C}^g.
\]


\subsection{Upper bound} 


Now, to characterize the eigenvalues of $P_\ell^\Gamma VP_\ell^\Gamma$, we use the minimax principle, namely we have 
\begin{align}
n_\pm(\lambda,P_\ell^\Gamma VP_\ell^\Gamma)=\min \text{codim }\left\{ U(\lambda)\subset \mathcal{E}_{\Delta_X}(\pi\ell);\; 
\left<P_\ell^\Gamma VP_\ell^\Gamma f,f\right>\le\lambda \norm{f}^2_{X},\, f\in U(\lambda)\right\}.
\end{align}
 
Consider the space  
$$U(\lambda)=\overline{\mbox{span}}\left\{\Theta_{k,j,p,q}(.|\tau)\;|\;k\in\Z^{r+s}/D\Z^{r+s} \; j\in (\Z^+)^{r+s}\;q\in (\Z^+)^s;\; |j|+|q|=\ell;\; p\ge m\right\}$$
where \(p \ge m \) is understood componentwise: \( p_i \ge m_{i} \) for all \( i = 1, \cdots, s \). $m=(m_1,\cdots, m_{s})$ will be chosen later depending on $\lambda$. We may suppose also that $m_i\ge \ell$.

For any $f \in U(\lambda)$, we have the expansion
\[
f(z,z^\perp) = \sum a_{k,j,p,q} \Theta_{k,j,p,q}((z,z^\perp)|\tau),
\]
where the sum is taken over $k \in \mathbb{Z}^{r+s}/D\mathbb{Z}^{r+s}$, $j \in (\mathbb{Z}^+)^{r+s}$, $q \in (\mathbb{Z}^+)^s$ with $|j| + |q| = \ell$ and $p \geq m$.
Recall that the norm of $f$ is given by:
\[
\|f\|_X^2 = \sum_{\substack{k,j,p,q \\ |j|+|q|=\ell}} |a_{k,j,p,q}|^2 \pi^{(g-s)/2} e^{2\pi k B^{-1} k} (p+q)! q! 2^{|j|} j!.
\]

Now, note that the quadratic form satisfies
\begin{align*}
\langle P_\ell^\Gamma V P_\ell^\Gamma f, f \rangle &= \int_{F_\Gamma} |f(z,z^\perp)|^2 V(z,z^\perp) e^{-\pi H((z,z^\perp),(z,z^\perp))} dA(z) dA(z^\perp) \\
&\leq \int_{F_\Gamma} |f(z,z^\perp)|^2 V^+(z,z^\perp) e^{-\pi H((z,z^\perp),(z,z^\perp))} dA(z) dA(z^\perp),
\end{align*}
where $V^+$ is the upper bounding function defined previously.
Using the Parseval identity in $L^2([0,1]^{r+s},dx)$ (since $x \mapsto f(z, z^{\perp})$, with $x = \Re(z)$, can be expressed 
as a Fourier series with exponents $e^{2\pi i (Dn+k)x}$), we obtain
		\begin{align*}
        \int_{F_\Gamma} |f(z,z^\perp)|^2 & V^+(z,z^\perp)   e^{-\pi H((z,z^\perp),(z,z^\perp))}dA(z)dA(z^\perp)\\
        \lesssim\sum_{n,k}e^{2\pi kB^{-1}k}&\int_{G_{\tau_1}\times U_2} e^{-2\pi B(y+\Im(\tau_{1})n+B^{-1}k,y+\Im(\tau_{1})n+B^{-1}k)-\pi\|z^\perp+\tau_2n\|_{\C^s}^2}\\&\times\Big|\sum_{\underset{|j|+|q|=\ell}{j,p,q}}a_{k,j,p,q}\Psi_{j}^B(n,k;y)\mathbf{H}_{p,q}(z^\perp+\tau_2n)\Big|^2dy dA(z^\perp).
  \end{align*}  
 Here, $G_{\tau_1}$ represents the torus $\mathbb{R}^{r+s}/\Im(\tau_{1})\mathbb{Z}^{r+s}$. 

Performing the change of variables: $z^\perp + \tau_{2}n \mapsto z^\perp$ and $y + B^{-1}k \mapsto y$
in the integral yields 
 \begin{align*}\int_{F_\Gamma}& |f(z,z^\perp)|^2V^+(z,z^\perp)   e^{-\pi H((z,z^\perp),(z,z^\perp))}dA(z)dA(z^\perp)\\
 &= \sum_{n,k}e^{2\pi kB^{-1}k}\int_{G_{\tau_1}+B^{-1}k} e^{-2\pi B(y+\Im(\tau_{1})n,y+\Im(\tau_{1})n)}\\&\times\int_{\C^s}\Big|\sum_{\underset{|j|+|q|=\ell}{j,p,q}}a_{k,j,p,q}\Psi_{j}^B(n,0;y)\mathbf{H}_{p,q}(z^\perp)\Big|^2e^{-\pi\|z^\perp\|_{\C^s}^2}\mathbf{1}_{U_2}(z^\perp-\tau_2 n) dA(z^\perp) dy.
  \end{align*} 
 Analyzing the symbol, we observe that the upper bound reduces to a Toeplitz operator whose symbol is given by the periodization of $\mathbf{1}_{U_2}$ weighted by Gaussian coefficients $e^{-2\pi B(\Im(\tau_{1})n,\Im(\tau_{1})n)}$. Technically, we estimate the integral over a set of the form $U_2 + \tau_2 n$ by replacing it with an integral over a suitable collection of “polyannulus”, and then exploit the exponential decay of the Gaussian coefficients. Namely, since \( U_2 \) is a bounded open subset of \( \mathbb{C}^s \), we can find \( \rho > 0 \) (independent of \( n \)) such that  
\( U_2 + \tau_2 n \subset C(\tau_2n - \rho, \tau_2n + \rho), \) 
where \( C(\tau_2n - \rho, \tau_2n + \rho) \) is the polyannulus, i.e., the product of annuli centered at the origin with radii  
\( R_1 = (\tau_2n)_i - \rho\) and \( R_2 = (\tau_2n)_i + \rho, \) for $i=1,\cdots,s$.  
 Next, using the orthogonality of the complex Hermite polynomials $\mathbf{H}_{p,q}$ in polar coordinates (see \eqref{complex-Hermite}), we get 
  \begin{align*}\int_{\C^s}&\big|\sum_{\underset{|j|+|q|=\ell}{j,p,q}}a_{k,j,p,q}\Psi_{j}^B(n,0;y)\mathbf{H}_{p,q}(z^\perp)\big|^2e^{-\pi\|z^\perp\|_{\C^s}^2}\mathbf{1}_{U_2}(z^\perp-\tau_2 n) dA(z^\perp)\\
  &\lesssim \sum_{\underset{|j|+|q|=\ell}{j,q}} \big|a_{k,j,p,q}\Psi_{j}^B(n,0;y)\big|^2\int_{C(\tau_2n - \rho, \tau_2n + \rho)}|\mathbf{H}_{p,q}(z^\perp)|^2e^{-\pi\|z^\perp\|_{\C^s}^2} dA(z^\perp).
  \end{align*}
  
   Using the fact that the Laguerre polynomials satisfy the inequality
\[
|L_q^{(p)}(\xi)| \le 2^q \frac{(p+q)^{q}}{q!}|\xi|^q,\quad |\xi|\ge 1,
\]
which follows directly from their explicit expression, we obtain 
 \begin{align*}
 \int_{C(\tau_2n - \rho, \tau_2n + \rho)}|\mathbf{H}_{p,q}(z^\perp)|^2e^{-\pi\|z^\perp\|_{\C^s}^2}\lesssim\prod_{i=1}^s(p_i+q_i)^{2q_i}|\sqrt\pi((\tau_2n)_i+\delta)|^{2(p_i+q_i)}e^{-\pi\|\tau_2n\|_{\C^s}^2+C\|\tau_2n\|_{\C^s}}.
  \end{align*}
  
On the other hand, since $\Z^{r+s}/D\Z^{r+s}$ is a finite set, the domain $G_{\tau_1} + B^{-1}k$ is bounded. It follows that there exists a constant $A > 0$ such that
   \begin{align*}\Big|e^{-2\pi B(y+\Im(\tau_{1})n,y+\Im(\tau_{1})n)+C\|\tau_2n\|_{\C^s}}\Psi_{j}^B(n,0;y)\Big|
   \lesssim e^{-2\pi B(\Im(n),\Im(n))+A|n|_{r+s}}.
  \end{align*} 

 Combining the above estimate, we get 
 \begin{align*}\int_{F_\Gamma} |f(z,z^\perp)|^2V^+(z,z^\perp) &   e^{-\pi H((z,z^\perp),(z,z^\perp))}dA(z)dA(z^\perp)\\&
 \lesssim\sum_{\underset{|j|+|q|=\ell}{k,j,p,q}}e^{2\pi kB^{-1}k}|a_{k,j,p,q}|^2\sum_{n}e^{-2\pi B(\Im(n),\Im(n))+A|n|_{r+s}}\\ &\qquad\times \prod_{i=1}^s(p_i+q_i)^{2q_i}|\sqrt\pi((\tau_2n)_i+\delta)|^{2(p_i+q_i)}e^{-\pi\|\tau_2n\|_{\C^s}^2}\\&
 \lesssim \sum_{\underset{|j|+|q|=\ell}{k,j,p,q}}e^{2\pi kB^{-1}k}|a_{k,j,p,q}|^2(p+q)!q!2^{|j|}j!\sum_{n}e^{-2\pi B(\Im(n),\Im(n))+A|n|_{r+s}}\\ &\qquad\times\prod_{i=1}^s(p_i+q_i)^{2q_i}\frac{|\sqrt\pi((\tau_2n)_i+\delta)|^{2(p_i+q_i)}}{(p_i+q_i)!}e^{-\pi\|\tau_2n\|_{\C^s}^2} .
  \end{align*}

Since $B$ is positive definite, we can choose $\kappa > 0$ such that  
\begin{align}\label{majo-up}
-\pi B(\Im(n), \Im(n)) \;\le\; -\kappa \pi \|\tau_2 n\|_{\C^s}^2.
\end{align}  
This leads to  
\begin{align}\label{esti-series}
\sum_{n} &e^{-2\pi B(\Im(n),\Im(n)) + A|n|_{r+s}}
     \prod_{i=1}^s (p_i+q_i)^{2q_i}\,
     \frac{|\sqrt{\pi}\,((\tau_2 n)_i+\delta)|^{2(p_i+q_i)}}{(p_i+q_i)!}\,
     e^{-\pi\|\tau_2 n\|_{\C^s}^2} \\[4pt]
&\;\;\lesssim\;\;
\sum_{n} e^{-\pi B(\Im(n),\Im(n)) + A|n|_{r+s}}
     \prod_{i=1}^s (p_i+q_i)^{2q_i}\,
     \frac{|\sqrt{\pi}\,((\tau_2 n)_i+\delta)|^{2(p_i+q_i)}}{(p_i+q_i)!}\,
     e^{-\pi(1+\kappa)\|\tau_2 n\|_{\C^s}^2}.\nonumber
\end{align}
Next, observe that the supremum of the function
\[
t \;\longmapsto\; p^{2q}\,\frac{(t+\delta)^{2p}}{p!}\,e^{-(1+\kappa)t^2}
\]
is of the form
\[
e^{-2\log(1+\kappa)\, p \,+\, O(\log p)}.
\]
Hence, each term on the left-hand side of \eqref{esti-series} is bounded from above by  
\[
e^{-C\underset{i=1}{\overset{s}{\sum}}m_i},
\]
for some constant $C>0$.
 Therefore, we obtain
\[
\int_{F_\Gamma} |f(z,z^\perp)|^2V^+(z,z^\perp)   e^{-\pi H((z,z^\perp),(z,z^\perp))}dA(z)dA(z^\perp) \lesssim\  e^{-C \underset{i=1}{\overset{s}{\sum}} m_i} \|f\|_X^2,
\]
for some positive constant \( C > 0 \).
Thus, to guarantee that
\[
\left\langle P_\ell^\Gamma V P_\ell^\Gamma f, f \right\rangle \le \lambda \|f\|^2_{\mathcal{E}_{\Delta_X}(\pi \ell)}\quad f \in U(\lambda),
\]
it is sufficient to have
\[
\sum_{i=1}^s m_i \ge \frac{1}{C} |\log(\lambda)|.
\]
Therefore, for small \( \lambda \) we have
\begin{align*}
\operatorname{codim}(U(\lambda)) 
&= \sum_{\underset{|j| + |q| = \ell}{ k \in \mathbb{Z}^{r+s} / D \mathbb{Z}^{r+s},\; j,q}} 
\#\left\{ m \in (\mathbb{Z}^+)^s \;:\; \sum_{i=1}^s m_i \le \frac{1}{C} |\log(\lambda)| \right\} \\ & \lesssim \left|\log(\lambda) \right|^s=|\log(\lambda)|^{\frac{g-r}{2}}.
\end{align*}
 Thus, \[n(\lambda, P^\Gamma_\ell VP^\Gamma_\ell)\le \mbox{codim}(U(\lambda))\lesssim |\log(\lambda)|^{\frac{g-r}{2}}.
 \]


 \subsection{Lower bound}


To estimate the lower bound of the eigenvalues of $P_\ell^\Gamma VP_\ell^\Gamma$, we will use the minimax principle. Namely, we have 
\begin{align}
n_\pm(\lambda,P_\ell^\Gamma VP_\ell^\Gamma)=\max \text{dim }\left\{ L(\lambda)\subset \mathcal{E}_{\Delta_X}(\pi\ell);\; 
\left<P_\ell^\Gamma VP_\ell^\Gamma f,f\right>\ge\lambda \norm{f}^2_{X},\, f\in L(\lambda)\right\}.
\end{align}    

To estimate the lower bound, we recall that \( V^- = c\, \mathbf{1}_{O \times U_1} \) on the fundamental domain \( F_\Gamma \), where \( O \) is an open subset of \( \mathbb{T} \) and \( U_1 \subset \C^s \) is open. For technical reasons, we may choose \( O \) to have a specific structure. More precisely, we can find open intervals \( I_i \subset \mathbb{R}/\mathbb{Z} \) for \( i = 1, \ldots, s \), and an open subset \( J_{\tau_1} \) of the fundamental domain of \( \R^{r+s}/\Im(\tau_1)\Z^{r+s} \), so that we can choose
\[
O = \left( \prod_{i=1}^{r+s} I_i \right) \times J_{\tau_1}.
\]

Our starting point is to apply Parseval's identity to a function written as a combination of Hermite–Theta functions. However, this cannot be done directly due to the structure of the intervals \( I_i \) defined above. The key ingredient in this section is the following lemma:

\begin{lemma}\label{lemma-norme-equi} For $A$ and $\delta$ two positive real numbers, consider the following class of functions 
$$\mathcal K_{A,\delta}=\{f(x)=\sum_{k\in\Z}a_ke^{2i\pi k x}\,;\, |a_k|\le Ae^{-\delta k^2},\,\forall k\in \Z\}.$$
Then for every interval $I\subseteq (0,1)$, $|I|>0$, there exists a positive constant $C>0$ such that 
$$\int_I\left|f(x)\right|^2dx\ge C\int_0^1\left|f(x)\right|^2dx, \quad \forall f\in \mathcal K_{A,\delta}.$$
\end{lemma}
\begin{proof}
Consider the variational problem 
\begin{align}\label{min-att}\min_{f\in \mathcal  K_{A,\delta}\setminus \{0\}}\frac{\displaystyle\int_I \left|f(x)\right|^2dx}{\|f\|^2_{L^2(0,1)}}.\end{align}
By homogeneity,  this problem is equivalent to the following 
$$\min_{f\in \mathcal K_{A,\delta},\,\|f\|_{L^2(0,1)}=1}\ \int_I\left|f(x)\right|^2dx.$$
Next, notice that $\mathcal K_{A,\delta}$ is embedded in the set of entire functions on $\C$. Thanks to Montel's theorem,  $\mathcal K_{A,\delta}$ is a compact set of $L^2(0,1)$. Thus, the problem \eqref{min-att} has a solution.
\end{proof}
To use the above lemma, we need to show that every function in $\mathcal{E}_{\Delta_X}(\pi\ell)$ must be in the class $\mathcal K_{A,\delta}$, for some suitable $A$ and $\delta$. Note that every $f\in \mathcal{E}_{\Delta_X}(\pi\ell)$ can be written as 
\begin{align}
f(z,z^\perp)&=\sum_{\underset{|j|+|q|=\ell}{k\in\Z^{r+s}/D\Z^{r+s};j\in(\Z^+)^{r+s};q\in(\Z^+)^s}}\sum_{p\in(\Z^+)^s-q} a_{k,j,p,q}\Theta_{k,j,p,q}((z,z^\perp)|\tau) \nonumber\\
&=e^{\frac{\pi}{2}B(z,z)}\sum_{n\in\Z^{r+s};k\in\Z^{r+s}/D\Z^{r+s}}\Big(e^{i\pi\Im(\tau_1)nB\tau_1 n+2i\pi k\tau_1n-2\pi (Dn+k)y-\pi\left<z^\perp+\frac{1}{2}\tau_2n,\tau_2n\right>_{\C^s}}\nonumber \\ &\times\sum_{\underset{|j|+|q|=\ell}{j,q}} \sum_{p\in(\Z^+)^s-q}a_{k,j,p,q}\Psi_{j}^B(n,k;y)\mathbf{H}_{p,q}(z^\perp+\tau_2n)\Big)e^{2i\pi (Dn+k)x} \label{exp-f}.
\end{align}
\begin{lemma}
    There exist $A,\delta>0$, depending only on $\ell$, and $\mbox{supp}(V)$, such that 
    \begin{align*}
    \Big|& e^{i\pi\Im(\tau_1)nB\tau_1 n+2i\pi k\tau_1n-2\pi (Dn+k)y-\pi\left<z^\perp+\frac{1}{2}\tau_2n,\tau_2n\right>_{\C^s}}\\ &\qquad \times\sum_{\underset{|j|+|q|=\ell}{j,p,q}} a_{k,j,p,q}\Psi_{j}^B(n,k;y)\mathbf{H}_{p,q}(z^\perp+\tau_2n)\Big|\le Ae^{-\delta|n|^2_{r+s}}.
    \end{align*}
    For every $y\in G_{\tau_1}$ and $z^\perp\in U_1$, where $G_{\tau_1}$ represents $(\R^{r+s}/\Im(\tau_{1})\Z^{r+s})$.
\end{lemma}
\begin{proof}
  Note that for $f \in \mathcal{E}_{\Delta_X}(\pi \ell)$ with the expression \eqref{exp-f}, 
there exists a constant $C_\ell$, depending only on $\ell$, such that
    \[
    |a_{k,j,p,q}|^2\le  \frac{C_\ell}{(p+q)!}.
    \]
Now, using the fact  that $\overline{U_1}$ is compact, we see that
there exists a function $C(n)$ of polynomial growth, such that
  \[\Big| e^{-\pi\left<z^\perp+\frac{1}{2}\tau_2n,\tau_2n\right>_{\C^s}}\sum_{p} a_{k,j,p,q}\mathbf{H}_{p,q}(z^\perp+\tau_2n)\Big|\lesssim C(n).\]
In fact
\begin{align*}
    \Big|  e^{-\pi\left<z^\perp+\frac{1}{2}\tau_2n,\tau_2n\right>_{\C^s}} & \sum_{p} a_{k,j,p,q}\mathbf{H}_{p,q}(z^\perp+\tau_2n)\Big|\\ 
    &\lesssim  e^{-\frac\pi2\|z^\perp+\tau_2n\|_{\C^s}^2}\sum_{p} \frac{1}{\sqrt{(p+q)!}}|\mathbf{H}_{p,q}(z^\perp+\tau_2n)| \\
    &
    \lesssim  e^{-\frac\pi2\|z^\perp+\tau_2n\|_{\C^s}^2}\left(\sum_{p} \frac{1}{(p+q)!}\prod_{i=1}^s(p_i+q_i)^{2q_i+\alpha}|\sqrt{\pi}(z^\perp+\tau_2n)_i|^{2(p_i+q_i)}\right)^{\frac{1}{2}}\\
    &
    \qquad\qquad \times \left(\sum_p\prod_{i=1}^s\frac{1}{(p_i+q_i)^{\alpha}}\right)^{\frac{1}{2}}\\
    & \lesssim e^{-\frac\pi2\|z^\perp+\tau_2n\|_{\C^s}^2}\left(\sum_{p} \frac{1}{(p+q)!}\prod_{i=1}^s(p_i+q_i)^{2q_i+\alpha}|\sqrt{\pi}(z^\perp+\tau_2n)_i|^{2(p_i+q_i)}\right)^{\frac{1}{2}}\\
    & \lesssim e^{-\frac\pi2\|z^\perp+\tau_2n\|_{\C^s}^2} \left(|P(\sqrt{\pi}(z^\perp+\tau_2n))|e^{\pi\|z^\perp+\tau_2n\|_{\C^s}^2}\right)^{\frac{1}{2}} \\
    &
    \lesssim
    C(n),
    \end{align*}
  where $\alpha>1$.  
  
  Now, since $B$ is symmetric positive definite and $G_{\tau_1}$ is compact, we get that there exists  $\delta'>0$, such that
   \begin{align*}\Big|e^{-2\pi B(y+\Im(\tau_{1})n,y+\Im(\tau_{1})n)}\Psi_{j}^B(n,0;y)\Big|
   \lesssim e^{-\delta'|n|^2_{r+s}},\quad y\in G_{\tau_1}.
  \end{align*} 
  Now, it suffices to take $\delta>0$ and $A>0$ such that $e^{-\delta'|n|^2_{r+s}}C(n)\le A e^{-\delta|n|^2_{r+s}}$.
\end{proof}

Next, consider the space :
\[
L(\lambda)=\overline{\mbox{span}}\left\{\Theta_{k,j,p,q}(.|\tau)\;|\;k\in\Z^{r+s}/D\Z^{r+s}, \; j\in (\Z^+)^{r+s}, \;q\in (\Z^+)^s, \;\Big\{\begin{matrix}
    |j|+|q|=\ell\\-q\le p\le m
\end{matrix} \right\}.
\]
As in the previous section $m=(m_1,\cdots, m_{s})$ will be chosen later depending on $\lambda$.
For $f\in L(\lambda)$ which can be written as $f(z,z^\perp)=\sum a_{k,j,p,q}\Theta_{k,j,p,q}((z,z^\perp)|\tau)$, where the summation is taken over $k\in\Z^{r+s}/D\Z^{r+s}$, $j\in (\Z^+)^{r+s},\;q\in (\Z^+)^s;\; |j|+|q|=\ell$ and $-q_i\le p_i\le m_i$; $1\le i\le s$, we have 
\begin{align*}
    \left<P_\ell^\Gamma VP_\ell^\Gamma f,f\right>\ge \int_{F_\Gamma}& |f(z,z^\perp)|^2V^-(z,z^\perp)   e^{-\pi H((z,z^\perp),(z,z^\perp))}dA(z)dA(z^\perp) .
    \end{align*}
  Using Lemma \ref{lemma-norme-equi} as well as the Parseval identity in $L^2([0,1]^{r+s},dx)$, we obtain
		\begin{align*}\left<P_\ell^\Gamma VP_\ell^\Gamma f,f\right>&\gtrsim \sum_{n,k}e^{2\pi kB^{-1}k}\int_{J_{\tau_1}\times U_1} e^{-2\pi B(y+\Im(\tau_{1})n+B^{-1}k,y+\Im(\tau_{1})n+B^{-1}k)-\pi\|z^\perp+\tau_2n\|_{\C^s}^2}\\&\qquad\times\Big|\sum_{\underset{|j|+|q|=\ell}{j,q}}\sum_pa_{k,j,p,q}\Psi_{j}^B(n,k;y)\mathbf{H}_{p,q}(z^\perp+\tau_2n)\Big|^2dy dA(z^\perp)
        \\&= \sum_{n,k}e^{2\pi kB^{-1}k}\int_{(J_{\tau_1}+B^{-1}k)\times(U_1+\tau_2n)} e^{-2\pi B(y+\Im(\tau_{1})n,y+\Im(\tau_{1})n)-\pi\|z^\perp\|_{\C^s}^2}\\&\qquad\times\Big|\sum_{\underset{|j|+|q|=\ell}{j,q}}\sum_pa_{k,j,p,q}\Psi_{j}^B(n,0;y)\mathbf{H}_{p,q}(z^\perp)\Big|^2dy dA(z^\perp).
        \end{align*}
  At this stage, we cannot directly use the idea of polyannuli employed in the upper bound, due to the absence of a direction along which the set $U_1$ is translated by $\tau_2$, as well as the absence of an inequality of the type \eqref{majo-up}. To overcome this difficulty, we first establish the following lemma:
  \begin{lemma}
   Under the notations as above. There exist $\alpha>0 $ such that for every $m=(m_1,\cdots,m_s)\in(\Z^+)^s$ there exists $n_m=(n_1,\cdots,n_s,0,\cdots,0)\in(\Z^+)^{s+r}$ such that 
    \[
    \sqrt{m_i+\ell}\leq |(\tau_2n_m)_i|\leq \alpha \sqrt{m_i+\ell},\quad 1\le i\le s.
    \]
\end{lemma}
\begin{proof}
According to \eqref{tau2-form}, the matrix $\tau_2$ has the form 
\[
\tau_2 = \begin{pmatrix} G & (*) \end{pmatrix},
\]
where $G$ is the invertible matrix
\[
G = \begin{pmatrix}
a_1 & \tau_{1,2} & \cdots & \tau_{1,s} \\
0 & a_2 & \cdots & \tau_{2,s} \\
\vdots & \ddots & \ddots & \vdots \\
0 & \cdots & 0 & a_s 
\end{pmatrix}.
\]
Then, if we consider
\[
I = \prod_{i=1}^s \left[ \sqrt{m_i + \ell},\, \alpha \sqrt{m_i + \ell} \right],
\]
the result follows by choosing $\alpha$ large enough so that $G^{-1}(I)$ contains an integer point $n_m = (n_1, \dots, n_s)$.

\end{proof}
Now, let $n_m=(n_1,\cdots,n_s,0,\cdots,0)\in(\Z^+)^{s+r}$, such that 
$$\sqrt{m_i+\ell}\le |(\tau_2n_m)_i|\le \alpha\sqrt{m_i+\ell},\quad i=1,\cdots,s.$$
Then, by estimating the series from below using the term $n_m$, we obtain
        \begin{align*}\left<P_\ell^\Gamma VP_\ell^\Gamma f,f\right>&\gtrsim \sum_ke^{2\pi kB^{-1}k}\int_{(J_{\tau_1}+B^{-1}k)\times\C^s}\mathbf{1}_{U_1}(z^\perp-\tau_2n_m) e^{-2\pi B(y+\Im(\tau_{1})n_m,y+\Im(\tau_{1})n_m)-\pi\|z^\perp\|_{\C^s}^2}\\&\qquad\times\Big|\sum_{\underset{|j|+|q|=\ell}{j,q}}\sum_pa_{k,j,p,q}\Psi_{j}^B(n_m,0;y)\mathbf{H}_{p,q}(z^\perp)\Big|^2dy dA(z^\perp).
        \end{align*}

Without introducing additional notations, we may assume that \( U_1+\tau_2 n_m \) is a product of boxes of the form
\[
U_1 +\tau_2n_m= \prod_{i=1}^s \left\{ z_i = r_i e^{i\theta_i} \;\middle|\; |(\tau_2n_m)_i|\le r_i \le |(\tau_2n_m)_i|+r_{0,i},\ \theta_{0}^{n_m} \le \theta_i \le \theta_{1}^{n_m} \right\},
\]
 where $r_{0,i}>0$.

We denote \( a_{k,j,p,q} = 0 \) if \( p_i < q_i \) for some \( i = 1, \dots, s \).Using Corollary~\ref{lemma:toe-matrix} in the Appendix and the orthogonality of the complex Hermite polynomials, we obtain
\begin{align*}\int_{U_1+\tau_2n_m}& e^{-\pi\|z^\perp\|_{\C^s}^2}\Big|\sum_{\underset{|j|+|q|=\ell}{j,q}}\sum_pa_{k,j,p,q}\Psi_{j}^B(n_m,0;y)\mathbf{H}_{p,q}(z^\perp)\Big|^2 dA(z^\perp)\\& 
\gtrsim e^{-\gamma_1|m|}\sum_{\underset{ -\ell\le p_i\le m_i}{p}}\int_{I_{n_m}} \prod_i|(\sqrt{\pi}z^\perp)_i|^{2p_i}e^{-\pi\|z^\perp\|_{\C^s}^2}\\ &\times \Big|\sum_{\underset{|j|+|q|=\ell}{j,q}}a_{k,j,p,q}\Psi_{j}^B(n_m,0;y)\prod_iL_{q_i}^{(p_i)}(\pi|(z^\perp)_i|^2)\Big|^2 dA(z^\perp)
        \end{align*}  
Here, \( I_{n_m} \) denotes the interval box  
\(
I_{n_m} = \prod_{i=1}^s \left[\, |(\tau_2 n_m)_i|,\; |(\tau_2 n_m)_i| + r_{0,i} \,\right].
\)
Now, note that for \( z \in U_1+\tau_2n_m \) and \( p_i \le m_i \), we have the following inequality:
\[
|(\sqrt{\pi}\, z^\perp)_i|^{2p_i} \ge |(\tau_2 n_m)_i|^{2p_i} \ge \left( \sqrt{m_i + \ell} \right)^{2p_i} \gtrsim (p_i + q_i)!.
\]
On the other hand, for \( y \) in the compact set \(K_k:= J_{\tau_1} + B^{-1}k \), we have:
\[
-2\pi B\big(y + \Im(\tau_1) n_m,\; y + \Im(\tau_1) n_m\big) - \pi \| z^\perp \|_{\mathbb{C}^s}^2 \ge -C |\tau_2 n_m|^2 \ge -\gamma_2 (|m|+\ell).
\]
Combining these two facts, we obtain that the quantity  
\(
\int_{F_\Gamma} |f(z)|^2 V^- e^{-\pi H(z,z)}\, dA(z)
\)
is bounded from below (up to a constant depending only on \( \ell \)) by
\begin{align*}
e^{-\gamma_3|m|}&\sum_{k,p}e^{2\pi kB^{-1}k}(p+q)!\\& \times\int_{K_k\times I_{n_m}}  \Big|\sum_{\underset{|j|+|q|=\ell}{j,q}}a_{k,j,p,q}\Psi_{j}^B(n_m,0;y)\prod_iL_{q_i}^{(p_i)}(\rho_i^2)\Big|^2 dy \rho_id\rho_i.
        \end{align*} 
To conclude, we use the following lemma :
\begin{lemma}\label{lemma:indep-poly}
    Keep the notations as above. Then, there exists a positive integer $n(\ell)$ such that
    \[\small
    \int_{K_k\times I_{n_m}}  \left|\sum_{\substack{|j|+|q|=\ell}} a_{j,q}\,\Psi_{j}^B(n_m,0;y)\big)\prod_i L_{q_i}^{(p_i)}(\rho_i^2)\right|^2 dy\, \rho_i d\rho_i \gtrsim \left(\prod_i m_i\right)^{-n(\ell)} \sum_{\substack{|j|+|q|=\ell}} |a_{j,q}|^2
    \]
\end{lemma}
\begin{proof}The proof of this lemma is inspired by some ideas from \cite[Lemma 5.3]{Melgard-Rozenblum-2003}, although we are working in a different setting.
Consider the matrix $M$ with coefficients $M_{(j,q),(j',q')}$ defined by
\[
    \int_K \Psi_{j}^B(n_m,0;y)\Psi_{j'}^B(n_m,0;y)\,dy \int_{I_{n_m}} \prod_i L_{q_i}^{(p_i)}(\rho_i^2) L_{q_i'}^{(p_i)}(\rho_i^2) \rho_i d\rho_i.
    \]
    Since the coefficients of the Laguerre polynomials $L_{q_i'}^{(p_i)}$ are polynomials in $p_i$ and $p_i \le m_i$, it is not difficult to see that all eigenvalues of $M$ are bounded (up to a constant depending only on $\ell$) by $\left(\prod_i m_i\right)^{3\ell}$. Indeed, the $j$-th coefficient of the Laguerre polynomial $L_{q_i}^{(p_i)}(\rho_i^2)$ is
    \[
    \binom{p_i + q_i}{q_i - j} \frac{1}{j!} q_i!,
    \]
    which is a polynomial in $p_i$ of degree $q_i-j$. Therefore,
    \begin{align*}
        \int_{|(\tau_2n_m)_i|}^{|(\tau_2n_m)_i| + r_i} L_{q_i}^{(p_i)}(\rho_i^2) L_{q_i'}^{(p_i)}(\rho_i^2) \rho_i d\rho_i
        &= \sum_{j=0}^{q_i + q_i'} Z_j(p_i) \left[\left(|(\tau_2n_m)_i| + r_i\right)^{2j+2} - \left(|(\tau_2n_m)_i|\right)^{2j+2}\right],
    \end{align*}
    where the coefficients $Z_j(p_i)$ are polynomials in $p_i$ of degree $q_i + q_i' - j$. 

    Taking into account that $n_m$ is chosen such that $\sqrt{m_i+\ell} \le |(\tau_2n_m)_i| \le \alpha\sqrt{m_i+\ell}$, and that $p_i \le m_i$, we deduce that
    \begin{align*}
        \int_{|(\tau_2n_m)_i|}^{|(\tau_2n_m)_i| + r_i} L_{q_i}^{(p_i)}(\rho_i^2) L_{q_i'}^{(p_i)}(\rho_i^2) \rho_i d\rho_i \asymp m_i^{q_i+q'_i+\frac{1}{2}},
    \end{align*}
 Therefore, for $m_i$ large enough, $i=1,\dots,s$,
    \[
    \int_{I_{n_m}} \prod_i L_{q_i}^{(p_i)}(\rho_i^2) L_{q_i'}^{(p_i)}(\rho_i^2) \rho_i d\rho_i \asymp \prod_i m_i^{q_i + q_i' + \frac{1}{2}}.
\]
    The coefficients of $\mathbf{H}_j$ are independent of $p_i$ and $m_i$, so we also have
    \[
   \int_K \Psi_{j}^B(n_m,0;y)\Psi_{j'}^B(n_m,0;y)\,dy  \asymp \prod_i |(Dn_m)_i|^{j_i+{j}_i'}\asymp  \prod_i |(\tau_2n_m)_i|^{j_i+j_i'} \asymp \prod_i m_i^{(j_i + j_i')/2}.
    \]
    We then obtain the following estimate for the coefficients of the matrix $M$:
    \[
  M_{(j,q),(j',q')} \asymp \prod_im_i^{p_i+q'_i+(j_i+j'_i)/2+\frac{1}{2}}.
    \]
Now, since all coefficients of the matrix $M$ are asymptotically polynomial in $m$ and $\det(M)$ is non-vanishing, evaluating the determinant of $M$ yields that, for $m_i$ large enough, $i = 1, \dots, s$, there exists a positive integer $n'(\ell)$ such that
    \[
    \det M \gtrsim  \left(\prod_i m_i\right)^{n'(\ell)}.
    \]
  Combining this with the fact that all eigenvalues $\lambda(M)$ of $M$ are bounded from above by $\left(\prod_i m_i\right)^{3\ell}$, which can be readily obtained using the Cauchy-Schwarz inequality, we get $$ \left(\prod_i m_i\right)^{n'(\ell)}\le \det M = \prod \lambda(M) \le \lambda_{\min} \left(\prod_i m_i\right)^{n''(\ell)}.$$ This gives the desired estimate.


\end{proof}
 
 Using the above lemma, we can obtain a positive constant $C$ such that
 \begin{align*}\int_{F_\Gamma}|f(z)|^2V^-e^{-\pi H(z,z)}dA(z)
         &\gtrsim e^{-C|m|}\sum_{\underset{|j|+|q|=\ell}{k,j,q}}e^{2\pi kB^{-1}k}\sum_{p}(p+q)!|a_{k,j,p,q}|^2\\&
 \gtrsim e^{-C|m|}\|f\|_X^2.
 \end{align*}
 Thus, to guarantee that $\left<P_\ell^\Gamma VP_\ell^\Gamma f,f\right>\ge\lambda \norm{f}^2_{X}$,  it is sufficient to have $$C\sum_{i=1}^sm_i\le |\log(\lambda)|.$$
 Then, for $\lambda$ small, we have
 \begin{align*}\mbox{dim}(L(\lambda))&=\sum_{\underset{|j|+|q|=\ell}{k\in\Z^{r+s}/D\Z^{r+s},j,q}}\#\{m\in(\Z^+)^{s}\;,\;\gamma\sum_{i=1}^sm_i\le |\log(\lambda)|\}\\&
\gtrsim \left(|\log(\lambda)|\right)^s {=|\log(\lambda)|^{\frac{g-r}{2}}}.
 \end{align*}
Thus, \[n(\lambda, P^\Gamma_\ell VP^\Gamma_\ell)\ge \mbox{dim}(L(\lambda))\gtrsim {|\log(\lambda)|^{\frac{g-r}{2}}}.
 \]


\section{The case : $g-r-2s>0$ \label{S-4}}


In this section, we still assume that $\Gamma$ spans $\C^g$ over $\C$.
In addition to the decomposition \eqref{decomposition-tau}, we decompose \( \tau_{1} \) as follows:
\[
\tau_1 = \begin{pmatrix}
\tau_{1,1} \\
\tau_{1,2}
\end{pmatrix}
\]
where the matrices \( \tau_{1,1} \) and \( \tau_{1,2} \) are given by
\[
\tau_{1,1} = (\tau_{qj})_{\underset{1 \leq j \leq r+s}{1 \leq q \leq r+s} } \in \C^{(r+s)\times(r+s)}, \quad
\tau_{1,2} = (\tau_{qj})_{\underset{1 \leq j \leq r+s}{r+s+1 \leq q \leq g-s}} \in \C^{(g-r-2s)\times(r+s)}.
\]
By permuting the vectors \( \omega_j \) for \( 1 \leq j \leq g-s \), if necessary, we may assume that \( \Im(\tau_{1,1}) \) is invertible.
We may then choose a fundamental domain of \( \C^g/\Gamma \) as \( \T \times \A \times \C^s \), where \( \T \) represents the compact group
\(
\C^{r+s} / \left( \Z^{r+s} + i\Im(\tau_{1,1}) \Z^{r+s} \right),
\)
and \( \A \) represents the cylindrical group \( (\C/\Z)^{g - r - 2s} \).

By our assumption, we can find open (relatively compact) sets \( O \subset \T \), \( A_1, A_2 \subset \A \) — with \( A_2 \) taken of the form \( A_2 = [0,1]^{g - r - 2s} \times A \), where \( A \) is a compact subset of \( \R^{g - r - 2s} \) — and open subsets \( U_1, U_2 \subset \C^s \), such that
\[
c \le V \quad \text{on } O \times A_1 \times U_1, \qquad V \le C \quad \text{on } \T \times A_2 \times U_2.
\]
We define the following two functions on the fundamental domain \( F_\Gamma \):
\[
V^- := c \mathbf{1}_{O \times A_1 \times U_1}, \qquad V^+ := C \mathbf{1}_{\T \times A_2 \times U_2}.
\]
These functions can be extended to \( \C^g \) by periodicity with respect to \( \Gamma \). It is then clear that
\[
V^- \leq V \leq V^+.
\]

In this case, we identify the first component \( z \) of the variable \( (z, z^\perp) \) with \( (z_1, z_2) \in \C^{r+s} \times \C^{g - r - 2s} \). Then, the variable \( (z, z^\perp) \) is decomposed as \( (z_1, z_2;\ z^\perp) \). In these coordinates, the Hermite–theta function is given by:

 \begin{align}\label{eigenfun-2}
\Theta_{k,j,p,q}\left((z_1,z_2;z^\perp)\mid\tau\right) &= e^{\frac{\pi}{2}B(z,z)} \sum_{n \in \mathbb{Z}^{r+s}} e^{i\pi \Im(\tau_1) n B \tau_1 n + 2i\pi k \tau_1 n + 2i\pi (Dn + k_1) z_1+2i\pi k_2z_2}\nonumber\\\times e^{ - \pi \langle z^\perp + \tfrac{1}{2} \tau_2 n, \tau_2 n \rangle_{\mathbb{C}^s}} 
&\Psi_{j}^B(n,k;y) \, \mathbf{H}_{p,q}(z^\perp + \tau_2 n),
\end{align}
for \(k:=(k_1,k_2) \in \mathbb{Z}^{r+s} / D \mathbb{Z}^{r+s}\times \Z^{g-r-2s}\), \(j \in (\mathbb{Z}^+)^{g-s}\), \(q \in (\mathbb{Z}^+)^s\), and \(p \in (\mathbb{Z}^+)^s - q\). We also recall that the norm is given by 
\[
\norm{\Theta_{k,j,p,q}(.\big|\tau)}_{X}^2=\sqrt{\pi}^{g-s}e^{2\pi k B^{-1}k}(p+q)!q!2^{|j|}j!.
\]


\subsection{Upper bound} 


We split $k$ as above:  $ k = (k_1, k_2)\in\Z^{r+s}/D\Z^{r+s}\times\Z^{g-r-2s}$. For $m=(m_1,m_2)$; \( m_1 = (m_{1,1}, \dots, m_{1,s}) \in (\mathbb{Z}^+)^s \) and \( m_2 = (m_{2,1}, \dots, m_{2,g-r-2s}) \in (\mathbb{Z}^+)^{g-r-2s} \), we consider the space:
\[
U(\lambda) = \overline{\mathrm{span}}\left\{ \Theta_{k,j,p,q}(\cdot \mid \tau) \;\middle|\;,\  |j| + |q| = \ell,\; 
    p \ge m_1,\ 
 k_{2} \gea m_{2}  \right\}
\]
where \( p \ge m_1 \) is understood componentwise: \( p_i \ge m_{1,i} \) for all \( i = 1, \dots, s \) and the notation $k_{2} \gea m_{2} $ is understood componentwise in absolute value : \( |k_{2,i}| \ge m_{2,i} \) for all \( i = 1, \dots, g-r-2s \). $\lambda$ will be chosen later depending on $m$.  As in the previous section, we may assume that \( m_{1,i} \ge \ell \).

Let
\[
f(z_1, z_2; z^\perp) = \sum a_{k,j,p,q} \Theta_{k,j,p,q}(z_1, z_2; z^\perp) \in U(\lambda),
\]
where the summation is taken over \( k = (k_1, k_2) \in \mathbb{Z}^{r+s} / D \mathbb{Z}^{r+s} \times \mathbb{Z}^{g - r - 2s} \), \( j \in (\mathbb{Z}^+)^{r+s} \), \( q \in (\mathbb{Z}^+)^s \) such that \( |j| + |q| = \ell \), with \( p \ge m_1 \) and \( k_2 \gea m_2 \). We have:
\[
\|f\|_X^2 = \sum |a_{k,j,p,q}|^2\ \sqrt{\pi}^{g-s}e^{2\pi k B^{-1}k}(p+q)!q!2^{|j|}j!,
\]
and
\[
\left\langle P_\ell^\Gamma V P_\ell^\Gamma f, f \right\rangle \le \int_{F_\Gamma} |f(z_1, z_2; z^\perp)|^2 V^+(z_1, z_2; z^\perp) e^{-\pi (\overline{z_1}, \overline{z_2}) B(z_1, z_2) - \pi \|z^\perp\|^2_{\mathbb{C}^s}} \, dA(z) \, dA(z^\perp).
\]
Using Parseval’s identity in \( L^2([0,1]^{g-s}, dx) \), we obtain:
\begin{align*}
&\int_{F_\Gamma} |f(z_1, z_2; z^\perp)|^2 V^+(z_1, z_2; z^\perp) e^{-\pi (\overline{z_1}, \overline{z_2}) B(z_1, z_2) - \pi \|z^\perp\|^2_{\mathbb{C}^s}} \, dA(z) \, dA(z^\perp) \\
&= \sum_{\substack{n, k \\ k_2 \gea m_2}} e^{2\pi k B^{-1}k} \int_{(y, z^\perp) \in (G_{\tau_{1,1}} \times A) \times U_2} e^{-2\pi B(y + \Im(\tau_1)n + B^{-1}k, y + \Im(\tau_1)n + B^{-1}k) - \pi \|z^\perp + \tau_2 n\|^2_{\mathbb{C}^s}} \\
&\quad \times \Big| \sum_{\substack{|j| + |q| = \ell \\ p \ge m_1}} a_{k,j,p,q} \Psi_j^B(n,k; y) \mathbf{H}_{p,q}(z^\perp + \tau_2 n) \Big|^2 dy \, dA(z^\perp).
\end{align*}

Here, \( G_{\tau_{1,1}} \) represents \( \mathbb{R}^{r+s} / \Im(\tau_{1,1}) \mathbb{Z}^{r+s} \). 

Using the fact that  
\[
B \Im(\tau_1) = \begin{pmatrix} D \\ 0 \end{pmatrix},
\]
we can rewrite the exponential factor as:
\[
B(y + \Im(\tau_1)n + B^{-1}k, y + \Im(\tau_1)n + B^{-1}k) = B^{-1}\left(By + (Dn + k_1, k_2), By + (Dn + k_1, k_2)\right).
\]
Here, \( B^{-1} \) is the positive bilinear form on \( \mathbb{R}^{g -s} \) with matrix \( B^{-1} \). Then, by making the change of variables $By\mapsto y$ and using the fact that \( B(G_{\tau_{1,1}} \times A) \) is relatively compact, we can find two absolute positive constants \( \kappa_1 > 0 \) and \( \kappa_2 > 0 \) such that:
\[
e^{-2\pi B^{-1}(y + (Dn + k_1, k_2), y + (Dn + k_1, k_2))} \lesssim e^{-\kappa_1 \|y_1+Dn\|^2_{r+s} - \kappa_2 \|k_2\|^2_{g - r - 2s}},
\]
For every \( y = (y_1, y_2) \in B(G_{\tau_{1,1}} \times A) \),  
since \( B(G_{\tau_{1,1}} \times A) \) is compact, it is contained in a compact set of the form \( G \times \widetilde{A} \subset \mathbb{R}^{r+s} \times \mathbb{R}^{g - r - 2s} \).  
We then obtain:
\begin{align*}
\left\langle P_\ell^\Gamma V P_\ell^\Gamma f, f \right\rangle &\lesssim 
\sum_{\substack{n,k\\ k_2\gea m_2}}e^{2\pi k B^{-1}k-\kappa_2\|k_2\|^2_{g-r-2s}} \int_{G\times \widetilde{A}   \times U_1} e^{-\kappa_1 \|y_1+Dn\|^2_{r+s}- \pi \|z^\perp + \tau_2 n\|^2_{\mathbb{C}^s}} \\& \times\Big| \sum_{\substack{|j| + |q| = \ell \\ p \le m_1}} a_{k,j,p,q} \Psi_j^B(n,k; B^{-1}y) \mathbf{H}_{p,q}(z^\perp + \tau_2 n) \Big|^2 dy_1 dy_2 dA(z^\perp).
\end{align*}
Since \( \Psi_j^B(n,k; B^{-1}y) \) is a polynomial in \( k_2 \), then by  
repeating the same arguments as in the case \( g - r - 2s = 0 \), we obtain
\[
\left\langle P_\ell^\Gamma V P_\ell^\Gamma f, f \right\rangle \lesssim e^{-C_1 |m_1| - C_2 \|m_2\|^2_{g - r - 2s}} \|f\|_X^2,
\]
for some positive constants \( C_1 \) and \( C_2 \).  
Thus, to ensure that
\[
\left\langle P_\ell^\Gamma V P_\ell^\Gamma f, f \right\rangle \le \lambda \|f\|^2_{\mathcal{E}_{\Delta_X}(\pi \ell)},\quad f\in U(\lambda),
\]
it suffices to require:
\[
\sum_{i=1}^s m_{1,i} + \sum_{i=1}^{g - r - 2s} m_{2,i}^2 \ge \frac{1}{C} |\log(\lambda)|,
\]
where \( C = \max(C_1, C_2) \). Therefore, for small \( \lambda \), we have
\[
\operatorname{codim}(U(\lambda))= \sum_{\substack{|j| + |q| = \ell \\ k_1 \in \mathbb{Z}^{r+s} / D \mathbb{Z}^{r+s}}} 
\#\left\{ m \;\middle|\; \sum_{i=1}^s m_{1,i} + \sum_{i=1}^{g - r - 2s} m_{2,i}^2 \le \frac{1}{C} |\log(\lambda)| \right\}.
\]
Using the classical result on the number of lattice points in a ball:
\[
\#\left(\mathbb{Z}^d \cap B(0, R)\right) = V_d R^d + o(R^{d-1}),
\]
where \( V_d \) is the volume of the unit ball in \( d \)-dimensions, we obtain the estimate:
\[
\operatorname{codim}(U(\lambda)) \lesssim \left(|\log(\lambda)|\right)^{\frac{g - r}{2}}.
\]
Hence,
\[
n(\lambda, P^\Gamma_\ell V P^\Gamma_\ell) \le \operatorname{codim}(U(\lambda)) \lesssim \left(|\log(\lambda)|\right)^{\frac{g - r}{2}}.
\]


\subsection{Lower bound} 


As in the previous subsection, we write $ k = (k_1, k_2)\in\Z^{r+}/D\Z^{r+s}\times\Z^{g-r-2s}$, and $m=(m_1,m_2)$; \( m_1 = (m_{1,1}, \dots, m_{1,s}) \in (\mathbb{Z}^+)^s \) and \( m_2 = (m_{2,1}, \dots, m_{2,g-r-2s}) \in (\mathbb{Z}^+)^{g-r-2s} \). We consider the space  
\[
L(\lambda) = \overline{\mathrm{span}}\left\{ \Theta_{k,j,p,q}(\cdot \mid \tau) \;\middle|\;,\  |j| + |q| = \ell,\; 
    -q\le p \le m_1,\ 
 k_{2} \lea m_{2}  \right\}
\]
where 
$k_{2} \lea m_{2} $ is understood componentwise in absolute value : \( |k_{2,i}| \le m_{2,i} \) for all \( i = 1, \dots, g-r-2s \). The parameter $\lambda$ depends on $m$ and will be chosen later.  

Let
\(
f(z_1, z_2; z^\perp) = \sum a_{k,j,p,q} \Theta_{k,j,p,q}(z_1, z_2; z^\perp) \in L(\lambda),
\)
where the summation is taken over \( k = (k_1, k _2) \in \mathbb{Z}^{r+s} / D \mathbb{Z}^{r+s} \times \mathbb{Z}^{g - r - 2s} \), \( j \in (\mathbb{Z}^+)^{r+s} \), \( q \in (\mathbb{Z}^+)^s \) such that \( |j| + |q| = \ell \), with \( -q\le p \le m_1 \) and \( k_2 \lea m_2 \). We have:
\begin{align*}
\left\langle P_\ell^\Gamma V P_\ell^\Gamma f, f \right\rangle &\ge \int_{F_\Gamma} |f(z_1, z_2; z^\perp)|^2 V^-(z_1, z_2; z^\perp) e^{-\pi (\overline{z_1}, \overline{z_2}) B(z_1, z_2) - \pi \|z^\perp\|^2_{\mathbb{C}^s}} \, dA(z) \, dA(z^\perp).
\end{align*}
Note that the integrand function can be written in the following form:
\begin{align*} &\Big|f(z_1, z_2; z^\perp)\Big|^2  e^{-\pi (\overline{z_1}, \overline{z_2}) B(z_1, z_2) - \pi \|z^\perp\|^2_{\mathbb{C}^s}} \\ & =\Big|\sum_{k_2\lea m_2}\Big[\sum_{\underset{|j| + |q| = \ell,p \le m_1}{k_1,j,q,p}} a_{k,j,p,q}\sum_{n \in \mathbb{Z}^{r+s}} e^{i\pi \Im(\tau_1) n B \tau_1 n + 2i\pi k \tau_1 n + 2i\pi (Dn + k_1) z_1 - \pi \langle z^\perp + \tfrac{1}{2} \tau_2 n, \tau_2 n \rangle_{\mathbb{C}^s}} \\
&\qquad\times\Psi_{j}^B(n,k;y) \, \mathbf{H}_{p,q}(z^\perp + \tau_2 n)\Big]e^{2i\pi k_2z_2}\Big|^2e^{-2\pi yBy-\pi\|z^\perp\|_{\C^s}}
\end{align*}
which shows that it is a polynomial in \( e^{2i\pi x_2} \); \( x_2 = \Re(z_2) \). Then, by applying Corollary~\ref{lemma:toe-matrix} in the Appendix, we obtain
\begin{align*}
\left\langle P_\ell^\Gamma V P_\ell^\Gamma f, f \right\rangle &\gtrsim e^{-c|m_2|}
\sum_{k_2\lea m_2}\int_{O\times A\times U_1}\Big|\sum_{\underset{|j| + |q| = \ell,p \le m_1}{k_1,j,q,p}} a_{k,j,p,q}\sum_{n \in \mathbb{Z}^{r+s}} e^{i\pi \Im(\tau_1) n B \tau_1 n + 2i\pi k \tau_1 n + 2i\pi (Dn + k_1) z_1 } \\
&\qquad \times e^{- \pi \langle z^\perp + \tfrac{1}{2} \tau_2 n, \tau_2 n \rangle_{\mathbb{C}^s}}\Psi_{j}^B(n,k;y) \, \mathbf{H}_{p,q}(z^\perp + \tau_2 n)\Big)\Big|^2e^{-2\pi yBy-\pi\|z^\perp\|_{\C^s}}dydA(z^\perp),
\end{align*}
where $A$ is compact set in $\R^{g-r-2s}$. 

Using the same technique as in the section corresponding to the case \( g - r - 2s = 0 \), namely by applying Lemma~\ref{lemma-norme-equi}, we obtain
\begin{align*}
    \int_{O\times U_1}&\Big|\sum_{\underset{|j| + |q| = \ell,p \le m_1}{k_1,j,q,p}} a_{k,j,p,q}\sum_{n \in \mathbb{Z}^{r+s}} e^{i\pi \Im(\tau_1) n B \tau_1 n + 2i\pi k \tau_1 n + 2i\pi (Dn + k_1) z_1 } \\
&\qquad \times e^{- \pi \langle z^\perp + \tfrac{1}{2} \tau_2 n, \tau_2 n \rangle_{\mathbb{C}^s}}\Psi_{j}^B(n,k;y) \, \mathbf{H}_{p,q}(z^\perp + \tau_2 n)\Big)\Big|^2e^{-2\pi yBy-\pi\|z^\perp\|_{\C^s}}dy_1dA(z^\perp)\\&
\gtrsim \sum_{n, k_1} e^{2\pi k B^{-1}k} \int_{O_1 \times U_1} e^{-2\pi B^{-1}(By +(Dn+k_1,k_2), By + (Dn+k_1,k_2)) - \pi \|z^\perp + \tau_2 n\|^2_{\mathbb{C}^s}} \\
&\quad \times \Big| \sum_{\substack{|j| + |q| = \ell \\ p \le m_1}} a_{k,j,p,q} \Psi_j^B(n,k; y) \mathbf{H}_{p,q}(z^\perp + \tau_2 n) \Big|^2 dy_1 \, dA(z^\perp).
\end{align*}
Here $O_1$ is a relatively compact open subset of $\R^{r+s}$.
By making the change of variables \( By \mapsto y \), and using the fact that \( B \) is invertible and \( B(O \times A) \) is compact, we conclude that there exists an open subset \( \widetilde{O}_1 \subset \mathbb{R}^{r+s} \) and an open subset \( \widetilde{A} \subset \mathbb{R}^{g - r - 2s} \) such that
$
\widetilde{O}_1 \times \widetilde{A} \subset B(O_1 \times A)$. Without introducing new notation, we may assume that \( \widetilde{O}_1 = O_1 \) and \( \widetilde{A} = A \).
Then, we obtain 
\begin{align*}
\left\langle P_\ell^\Gamma V P_\ell^\Gamma f, f \right\rangle &\gtrsim e^{-c|m_2|}
\sum_{\substack{n,k\\ k_2\lea m_2}}e^{2\pi k B^{-1}k} \int_{O_1\times A \times U_1} e^{-2\pi B^{-1}(y_1+Dn+k_1,y_2+k_2); (y_1+Dn+k_1,y_2+k_2))}  \\
&\times e^{- \pi \|z^\perp + \tau_2 n\|^2_{\mathbb{C}^s}} \Big| \sum_{\substack{|j| + |q| = \ell \\ p \le m_1}} a_{k,j,p,q} \Psi_j^B(n,k; B^{-1}y) \mathbf{H}_{p,q}(z^\perp + \tau_2 n) \Big|^2 dy_1dy_2 \, dA(z^\perp).
\end{align*}
Now, since $B^{-1}$ is positive definite and $A$ is compact, we can find two positive constants $\kappa_1$ and $\kappa_2$ such that 
\begin{align*}
\left\langle P_\ell^\Gamma V P_\ell^\Gamma f, f \right\rangle &\gtrsim e^{-c|m_2|}
\sum_{\substack{n,k\\ k_2\lea m_2}}e^{2\pi k B^{-1}k-\kappa_1\|k_2\|^2_{g-r-2s}+C|k_2|} \int_{O_1\times A \times U_1} e^{-\kappa_2 \|y_1+Dn+k_1\|_{r+s}^2}  \\
&\times e^{- \pi \|z^\perp + \tau_2 n\|^2_{\mathbb{C}^s}} \Big| \sum_{\substack{|j| + |q| = \ell \\ p \le m_1}} a_{k,j,p,q} \Psi_j^B(n,k; B^{-1}y) \mathbf{H}_{p,q}(z^\perp + \tau_2 n) \Big|^2 dy_1 dy_2 dA(z^\perp).
\end{align*}
Repeating the same arguments as in the case \( g - r - 2s = 0 \), starting from the application of Corollary~\ref{lemma:toe-matrix} in the Appendix up to Lemma~\ref{lemma:indep-poly}, we obtain
\begin{align*}
\left\langle P_\ell^\Gamma V P_\ell^\Gamma f, f \right\rangle &\gtrsim e^{-C_1\|m_2\|^2_{g-r-2s}+O(|m_2|)-C_2|m_1|}\|f\|^2_X.
\end{align*}
Thus, to guarantee that $\left<P_\ell^\Gamma VP_\ell^\Gamma f,f\right>\ge\lambda \norm{f}^2_{X}$,  it is sufficient to have $$\|m_2\|^2_{g-r-2s}+|m_{1}|\le\frac1C  |\log(\lambda)|.$$ For $\lambda$ small, we have 
 \begin{align*}\mbox{dim}(L(\lambda))&=\sum_{\substack{|j| + |q| = \ell \\ k_1 \in \mathbb{Z}^{r+s} / D \mathbb{Z}^{r+s}}} 
\#\left\{ m \;\middle|\; \sum_{i=1}^s m_{1,i} + \sum_{i=1}^{g - r - 2s} m_{2,i}^2 \le \frac{1}{C} |\log(\lambda)| \right\}.
 \end{align*}
Hence,
\[
n(\lambda, P^\Gamma_\ell V P^\Gamma_\ell) \ge \operatorname{codim}(U(\lambda)) \gtrsim\left(|\log(\lambda)|\right)^{\frac{g - r}{2}}.
\]


\section{Isotropic subgroups\label{S-5}}

Let $\Gamma$ be an \emph{isotropic} subgroup of $\mathbb{C}^g$. That is the imaginary part of the Hermitian form, $E = \Im(H)$, vanishes on $\Gamma \times \Gamma$. Then it is necessary that the rank of $\Gamma$, denoted by $\mathrm{r} := \operatorname{rank}(\Gamma)$, satisfies $\mathrm{r} \le g$.
It follows that $\Gamma$ can be written as
\[
\Gamma = \mathbb{Z} \omega_1 + \cdots + \mathbb{Z} \omega_\mathrm{r}.
\]
Then, the complex vector space $\mathcal{V} := \operatorname{Span}_{\mathbb{C}}(\Gamma)$ has complex dimension $\mathrm{r}$, and $\{\omega_1, \dots, \omega_\mathrm{r}\}$ forms a basis of $\mathcal{V}$ over $\mathbb{C}$.

As above, we denote by $B$ the Gram matrix of $H$ restricted to $\mathcal{V}$, that is,
\[
B = \left( H(\omega_j, \omega_{j'}) \right)_{1 \le j, j' \le \mathrm{r}}.
\]
This matrix is real, symmetric, and positive definite. Then the family of functions
\begin{align}\label{eigenfun-isot}
    \Theta_{k,j,p,q}(z,z^\perp)
    &= e^{\frac{\pi}{2}B(z,z) + 2\pi i\, k\cdot z}\,
      \mathbf{H}_j\!\big(\sqrt{2\pi}\,B^{-1/2}(k + By)\big)\,
      \mathbf{H}_{p,q}(z^\perp);\quad z\in\mathcal V,z^\perp\in\mathcal V^\perp,
\end{align}
where
\(
k\in\mathbb{Z}^{r},\ j\in(\mathbb{Z}^+)^{r},\
q\in(\mathbb{Z}^+)^{\,g-r},\ p\in(\mathbb{Z}^+)^{\,g-r}-q,
\)
such that $|j|+|q|=\ell$, constitutes an orthogonal basis of the eigenspace $\mathcal{E}_{\Delta_X}(\pi\ell)$. Its norm is
\begin{equation}\label{norm-eigen}
    \big\|\Theta_{k,j,p,q}(\cdot\mid\tau)\big\|_{X}^{2}
    = \pi^{\,r/2}\,e^{2\pi\,kB^{-1}k}\,(p+q)!\;q!\;2^{|j|}\,j!.
\end{equation}

Using similar estimates as in the previous sections and applying the result from \cite{Melgard-Rozenblum-2003}, we find that the asymptotic behavior in this case reduces to analyzing the following expression: 
\begin{align*}
N_\ell^\pm(\lambda)&\sim \binom{\ell + g - 1}{g - 1}\#\left\{ m_1 \in \N^\mathrm{r},m_2\in\N^{g-\mathrm{r}}\;;\; 2\pi m_1B^{-1}m_1  +\sum_{i=1}^{g-\mathrm{r}} \log(m_{2,i}^{m_{2,i}})\le |\log(\lambda)| \right\}.
\end{align*}
To complete our argument, we require the following technical lemma:

\begin{lemma}\label{lem:asymptotic-iso}
Let $k,g \in \N$ with $1\le \mathrm{r}<g $, and let $B$ be a positive definite $\mathrm{r} \times \mathrm{r}$ matrix. Then as $x \to \infty$, we have the asymptotic estimate:
\[
\sum_{\substack{m_1 \in \N^\mathrm{r}, \ m_2 \in \N^{g-\mathrm{r}} \\ 2\pi m_1 B^{-1} m_1 + \sum_{i=1}^{g-\mathrm{r}} m_{2,i}\log m_{2,i} \leq x}} 1 
\sim \frac{\det(B^{1/2}) \operatorname{Vol}(S^{\mathrm{r}}) \mathcal B\left(g-\mathrm{r}+1,\frac{\mathrm{r}}{2}\right)}{(2\pi)^{\mathrm{r}/2} 2^{\mathrm{r}+1} (g-\mathrm{r})! } \cdot \frac{x^{g-\frac{\mathrm{r}}{2}}}{(\log x)^{g-\mathrm{r}}}
\]
Here $\operatorname{Vol}(S^{\mathrm{r}})$ denotes the volume of the unit sphere in $\mathbb{R}^{\mathrm{r}}$, and $\mathcal B(\cdot,\cdot)$ denotes the classical beta function.
\end{lemma}

We have then proved the following main result of this section:
\begin{theorem}
Let $\Gamma$ be an isotropic subgroup of $\mathbb{C}^g$ of rank $\mathrm{r}\le g$, and let $V$ be a nonnegative compactly supported function on $\C^g/\Gamma$ such that $V \geq \delta > 0$ on some open subset of $\C^g/\Gamma$. Then, for every $\ell \in \Z^+$, we have
\begin{align*}
N_\ell^\pm(\lambda) \sim \binom{\ell + g - 1}{g - 1}\frac{\det(B)^{\frac{1}{2}}\operatorname{Vol}(S^{\mathrm{r}}) \mathcal B\left(g-\mathrm{r}+1,\frac{\mathrm{r}}{2}\right)}{(2\pi)^{\mathrm{r}/2}2^{\mathrm{r}+1}(g-\mathrm{r})!}\frac{|\log \lambda|^{g-\frac{\mathrm{r}}{2}}}{\left(\log|\log\lambda|\right)^{g-\mathrm{r}}}.
\end{align*}
\end{theorem}
We finish this section by proving  Lemma~\ref{lem:asymptotic-iso}.
\begin{proof}[Proof of Lemma~\ref{lem:asymptotic-iso}]
    We define:
\begin{align*}
I(x) & = \# \left\{ (m_1,m_2) \in \N^\mathrm{r} \times \N^{g-\mathrm{r}} \;\Big|\; 2\pi m_1 B^{-1} m_1 + \sum_{i=1}^{g-\mathrm{r}} m_{2,i} \log(m_{2,i}) \leq x \right\} \\
& = \sum_{2\pi m_1 B^{-1} m_1 \leq x} \left(\sum_{\substack{m_2 \in \N^{g-\mathrm{r}} \\ \sum m_{2,i} \log m_{2,i} \leq x - 2\pi m_1 B^{-1} m_1}} 1 \right) 
\end{align*}
Applying \cite[Lemma 6.3]{Melgard-Rozenblum-2003}, it follows that
\begin{align*}
    I(x)& \sim \sum_{2\pi m_1 B^{-1} m_1 \leq x} \frac{1}{(g-\mathrm{r})!}\left(\frac{x - 2\pi m_1 B^{-1} m_1}{\log(x - 2\pi m_1 B^{-1} m_1)}\right)^{g-\mathrm{r}} \\
& \sim \frac{1}{2^\mathrm{r}(g-\mathrm{r})!} \int_{\{t \in \R^\mathrm{r} \mid t C^{-1} t \leq x\}} \left(\frac{x - t C^{-1} t}{\log(x - t C^{-1} t)}\right)^{g-\mathrm{r}} dt,
\end{align*}
where $C = \frac{1}{2\pi}B$. 

Making the change of variables $C^{-1/2}t = s$, we obtain:
\begin{align}
I(x) & \sim \frac{\det(B^{1/2})}{(2\pi)^{\mathrm{r}/2}2^\mathrm{r}(g-\mathrm{r})!} \int_{B(0,\sqrt{x})} \left(\frac{x - |s|^2}{\log(x - |s|^2)}\right)^{g-\mathrm{r}} ds \nonumber \\
& = \frac{\det(B^{1/2})\operatorname{Vol}(S^\mathrm{r})}{(2\pi)^{\mathrm{r}/2}2^k(g-\mathrm{r})!} \int_{0}^{\sqrt{x}} \left(\frac{x - r^2}{\log(x - r^2)}\right)^{g-\mathrm{r}} r^{\mathrm{r}-1} dr.
\end{align}

Now, consider the change of variable $u = x - r^2$:
\begin{align*}
I(x) & \sim \frac{\det(B^{1/2})\operatorname{Vol}(S^\mathrm{r})}{(2\pi)^{\mathrm{r}/2}2^{\mathrm{r}+1}(g-\mathrm{r})!} \int_{0}^{x} \left(\frac{u}{\log u}\right)^{g-\mathrm{r}} (x - u)^{\mathrm{r}/2 - 1} du \\
& = \frac{\det(B^{1/2})\operatorname{Vol}(S^\mathrm{r})}{(2\pi)^{\mathrm{r}/2}2^{\mathrm{r}+1}(g-\mathrm{r})!} \left[ \int_{1}^{x} + \int_{0}^{1} \left(\frac{u}{\log u}\right)^{g-\mathrm{r}} (x - u)^{\mathrm{r}/2 - 1} du \right].
\end{align*}

The dominant contribution comes from the first integral. For the integral from 1 to $x$, we make the substitution $u = xv$:
\begin{align*}
\int_{1}^{x} \left(\frac{u}{\log u}\right)^{g-\mathrm{r}} & (x - u)^{\mathrm{r}/2 - 1} du \\
&= x^{\mathrm{r}/2} \int_{1/x}^{1} \left(\frac{xv}{\log x + \log v}\right)^{g-\mathrm{r}} (1 - v)^{\mathrm{r}/2 - 1} dv \\
&\sim \frac{x^{g - \mathrm{r}/2}}{(\log x)^{g-\mathrm{r}}} \int_{0}^{1} v^{g-\mathrm{r}} (1 - v)^{\mathrm{r}/2 - 1} dv \quad \text{as } x \to \infty \\
&= \frac{x^{g - \mathrm{r}/2}}{(\log x)^{g-\mathrm{r}}} \mathcal{B}(g - \mathrm{r} + 1, \tfrac{\mathrm{r}}{2}).
\end{align*}

The integral from 0 to 1 is asymptotically negligible since:
\[
\int_{0}^{1} \left(\frac{u}{\log u}\right)^{g-\mathrm{r}} (x - u)^{\mathrm{r}/2 - 1} du \sim C x^{\mathrm{r}/2 - 1} = o\left(x^{g - \mathrm{r}/2}/(\log x)^{g-\mathrm{r}}\right).
\]

Thus, we obtain the final asymptotic:
\[
I(x) \sim \frac{\det(B^{1/2}) \operatorname{Vol}(S^\mathrm{r}) \mathcal{B}(g - \mathrm{r} + 1, \frac{\mathrm{r}}{2})}{(2\pi)^{\mathrm{r}/2} 2^{\mathrm{r}+1} (g - \mathrm{r})!} \frac{x^{g - \mathrm{r}/2}}{(\log x)^{g-\mathrm{r}}}.
\]
\end{proof}


\section{Arbitrary $\Gamma$\label{S-6}}


Throughout the previous sections, we have considered the case where $\Gamma$ spans $\mathbb{C}^g$ over $\mathbb{C}$. In the opposite case, i.e., if it does not span $\mathbb{C}^g$ over $\mathbb{C}$, then, denoting by $\mathcal{V}$ the complex subspace generated by $\Gamma$, we can decompose $\mathbb{C}^g$ as follows:
\[
\mathbb{C}^g = \mathcal{V} \oplus \mathcal{V}^\perp,
\]
where $\mathcal{V}^\perp$ is the orthogonal complement of $\mathcal{V}$ with respect to the Hermitian product $H$.

By bounding \( V \) from above and below with functions of the form \( C \mathbf{1}_{A \times B} \), where \( A \) is a compact subset of \( \widetilde{X} := \mathcal{V} / \Gamma \) and \( B \) is a compact subset of \( \mathcal{V}^\perp \), and using the fact that the Bochner Laplacian decomposes into separated variables as  
\[
\Delta_X = \Delta_{\widetilde{X}} + \Delta_{\mathcal{V}^\perp},
\]
we deduce that the Toeplitz operator can be written as a tensor product of the form  
\[
\widetilde P^\Gamma \mathbf{1}_A \widetilde P^\Gamma \otimes P^\perp \mathbf{1}_B P^\perp,
\]
where \( \widetilde{P}^\Gamma \) is the orthogonal projection from \( L^2_H(\widetilde{X}) \) onto the eigenspace \( \mathcal{E}_{\Delta_{\widetilde{X}}}(\pi \ell_1) \), and \( P^\perp \) is the orthogonal projection from \( L^2_H(\mathcal{V}^\perp) \) onto the eigenspace \( \mathcal{E}_{\Delta_{\mathcal{V}^\perp}}(\pi \ell_2) \), with \( \ell_1 + \ell_2 = \ell \).

Thus, based on the above result and \cite{Melgard-Rozenblum-2003}, we conclude the following asymptotic behavior:
\begin{align*}
N_\ell^\pm(\lambda)&\asymp \#\left\{ (m_1,m_2,m_3) \;\middle|\; \sum_{i=1}^s m_{1,i} + \sum_{i=1}^{g - r - 2s} m_{2,i}^2  +\sum_{i=1}^{\dim \mathcal V^\perp} m_{3,i}\log(m_{3,i})\le \frac{1}{C} |\log(\lambda)| \right\}\\&
\asymp \frac{\left(|\log(\lambda)|\right)^{\dim\mathcal{V}^\perp+\frac{g-r}{2}}}{\left(\log|\log(\lambda)|\right)^{\dim\mathcal{V}^\perp}}.
\end{align*}


\section{Appendix: On Teoplitz matrix}


Let \( f : [0, 2\pi) \to \mathbb{C} \) be an integrable function. One can construct its Toeplitz matrix by considering the Fourier coefficients:
\[
a_j = \frac{1}{2\pi} \int_{0}^{2\pi} f(x) e^{-ijx} dx, \quad j \in \mathbb{Z}.
\]

The Toeplitz matrix sequence \(\{T_n(f)\}\) associated with \(f\) is defined as follows:
\[
T_n(f) = 
\begin{pmatrix}
a_0 & a_{-1} & \cdots & a_{-n+1} \\
a_1 & \ddots & \ddots & \vdots \\
\vdots & \ddots & \ddots & a_{-1} \\
a_{n-1} & \cdots & a_1 & a_0
\end{pmatrix}
\in \mathbb{C}^{n \times n}, \quad n \in \mathbb{N}.
\]

Suppose now that $f$ is a bounded, nonnegative function that is positive almost everywhere on some nonempty open set. Then the minimal eigenvalue of the associated Toeplitz matrices $\{T_n(f)\}$ cannot decay faster than exponentially, i.e., not faster than $e^{-\gamma n}$ for some $\gamma > 0$.
More precisely:
\begin{theorem}[\cite{Serra-Tilli,Tilli}]
Let $f \in L^1([0,2\pi))$ be a real-valued, bounded function with essential infimum $m_f \geq 0$. Suppose there exists $\delta > 0$ and an open interval $I \subset [0,2\pi)$ such that $f(x) \geq m_f + \delta$ for almost every $x \in I$. Then there exist constants $\gamma > 0$ and $K > 0$ such that
\[
\lambda_{\min}(T_n(f)) - m_f \geq K e^{-\gamma n}
\]
holds for all $n \in \mathbb{N}$.
\end{theorem}

In our case, we will use a simple case of the above result. Let $I$ be an open interval in $(0, 2\pi)$ and consider $f = \mathbf{1}_I$. Then we have:

\begin{corollary}\label{lemma:toe-matrix}
Let $I$ be an open interval, and let $\lambda_{\min}(T_m(I))$ denote the smallest eigenvalue of the Toeplitz matrix $T_m(I)$ associated with $\mathbf{1}_I$. Then there exist constants $\gamma > 0$ and $K > 0$ such that
\[
\lambda_{\min}(T_m(I)) \geq K e^{-\gamma m}.
\]
\end{corollary}

Let $P_m$ denote the space of trigonometric polynomials in $e^{\pm i\theta}$ of degree at most $m$. The above result is equivalent to the statement that
\[
\int_I |p(e^{i\theta})|^2\, d\theta \geq Ke^{-\gamma m}\|p\|_{L^2(0, 2\pi)}^2, \quad \text{for all } p \in P_m.
\]


\begin{thebibliography}{99}



\bibitem{Abe-Kopfermann2001}Y. Abe, K. Kopfermann, 
		\newblock {\em Toroidal groups: line bundles, cohomology and quasi-Abelian
			varieties}, volume 1759.
		\newblock Springer Science \& Business Media, (2001).
		
\bibitem{Askour-Intissar-Mouayn}
	N. Askour, A. Intissar, Z. Mouayn.
	\newblock Explicit formulas for reproducing kernels of generalized Bargmann
	spaces on $\C^n$.
	\newblock {\em J. Math. Phys.}, {\bf 41}(5), 3057–-3067, 2000.

\bibitem{Askour-Mouayn} N. Askour Z. Mouayn.
\newblock Spectral decomposition and resolvent kernel for a magnetic Laplacian in $\C^n$.
\newblock {\em J. Math. Phys.} {\bf 41}, 6937–6943 (2000).

\bibitem{Benahmadi-Ziyat} A. Benahmadi, M. Ziyat,  
\newblock Spectral asymptotics for the Landau Hamiltonian on cylindrical surfaces. \newblock{ \em Lett. Math. Phys.}, {\bf 113}, 70 (2023). https://doi.org/10.1007/s11005-023-01695-7

\bibitem{Birman-Solomjak} M. S. Birman and M. Z. Solomjak, 
\newblock Spectral theory of selfadjoint operators in Hilbert space,
\newblock{\em Reidel, Dordrecht,} 1987.

\bibitem{Capocasa-Catanese1991}
F. Capocasa, F. Catanese.
\newblock Periodic meromorphic functions.
\newblock {\em Acta Math.}, {\bf 166} 27--68, 1991.

\bibitem{Chan}T. M. Chan, 
\newblock{The Index theorem for quasi-tori},  
\newblock{\it J. Math. Pures Appl.}, {\bf 100}(5), 2013.
            
\bibitem{Filonov-Pushnitski-2006}
 N. Filonov, and A. Pushnitski,
 \newblock{\it Spectral asymptotics of Pauli operators and orthogonal polynomials in complex domains,} 
 \newblock{  Comm. Math. Phys }, {\bf 264}(3), (2006): 759-772.


\bibitem{Ghanmi-Intisar-2008}
A. Ghanmi and A. Intissar, \newblock{\it Landau automorphic functions on $\C^n$ of magnitude $\nu$.} \newblock{  J.  Math. Phys.} 49, 8, 083503, (2008).

\bibitem{Hano-1981} 
J. Hano.
\newblock The complex Laplace-Beltrami operator canonically associated to a	polarized abelian variety.
\newblock In {\em Manifolds and Lie groups}. Springer, 109--144, 1981.
    
\bibitem{Intissar-Ziyat-2020}
	A. Intissar and  M. Ziyat,  
	\newblock{On the Bochner Laplacian operator on theta line bundle over quasi-tori},
\newblock{Comm. Partial Diff. Equat.}, 45(10), 1319–1334, 2020. 


\bibitem{Lungenstrass-raikov} T. Lungenstrass, G. Raikov. \newblock{ Local spectral asymptotics for metric perturbations of
the Landau Hamiltonian.} \newblock{Analysis and PDEs}, 8(5): 1237–1262, 2015.

	\bibitem{ Magnus-Oberhettinger-Soni}
	W. Magnus, F. Oberhettinger, R. Soni.
	\newblock {\em Formulas and theorems for the special functions of mathematical		physics}, volume~52.
	\newblock Springer Science \& Business Media, (2013).

\bibitem{Melgard-Rozenblum-2003}
M. Melgaard and G. Rozenblum, 
\newblock{\it  Eigenvalue asymptotics for weakly perturbed Dirac and Schr\"odinger operators with constant magnetic fields of full rank},
\newblock{Comm. Partial Diff. Equat.}, {\bf 28}(3-4), (2003), 697-736.



\bibitem{Raikov1}
G. D. Raikov, 
\newblock{\it Eigenvalue asymptotics for the Schr\"odinger operator with homogeneous magnetic potential and decreasing electric potential. I. Behaviour near the essential spectrum tips,}
\newblock{Comm.
Partial Diff. Equat.}, {\bf 15}(3), (1990),  407--434.




\bibitem{Raikov-Warzel-2002}
G. D. Raikov\ and\ S. Warzel, 
\newblock{\it Quasi-classical versus non-classical spectral asymptotics 
for magnetic Schr\"odinger operators with decreasing electric potentials},
\newblock{Rev. Math. Phys.,} {\bf 14}(10), (2002), 1051-1072.	

\bibitem{Rozenblum-Tashchiyan2} G. Rozenblum and G. Tashchiyan, \newblock{On the spectral properties of the perturbed Landau
Hamiltonian}, \newblock{Comm.
Partial Diff. Equat.} 33:4–6 (2008), 1048–1081.

\bibitem{Serra-Tilli} S. Serra Capizzano, P. Tilli, 
\newblock Extreme singular values and eigenvalues of non-Hermitian Toeplitz
matrices, 
\newblock{\em J. Comput. Appl. Math.} 108 (1999) 113–130.

\bibitem{Takayama}
S. Takayama.
\newblock{Adjoint linear series on weakly 1-complete K\"ahler manifolds II: Lefschetz type theorem on quasi-Abelian varieties},
\newblock{\it Math.~Ann.}, {\bf 312}, 363--385, 1998.


\bibitem{Tilli} P. Tilli, 
\newblock{Universal bounds on the convergence rate of extreme Toeplitz eigenvalues.}
\newblock{\em Linear Algebra Appl.} 366 (2003), 403–416.

\bibitem{Ziyat} M. Ziyat,
\newblock{Coherent state transform for Landau levels on quasi-tori.}
\newblock{Forum Mathematicum.} vol. 33, no. 1, 2021, pp. 271-282. https://doi.org/10.1515/forum-2020-0198




	


	
		
	
		
		
\end{thebibliography}
\end{document}